\documentclass[10pt]{article}
\usepackage{flafter,amsmath,amssymb,latexsym,psfrag,graphicx,color,indentfirst}
\usepackage{subcaption} 
\usepackage{amsthm}
\usepackage[margin=2.5cm]{geometry}
\usepackage{float}
\usepackage{booktabs}
\usepackage{enumitem} 
\usepackage{mathrsfs} 

\usepackage[colorlinks,
linktocpage=true,
linkcolor=black,
citecolor=black,
urlcolor=black,
anchorcolor=black
]{hyperref}

\usepackage[numbers,sort&compress]{natbib}

\DeclareGraphicsExtensions{.eps,.pdf,.jpg,.png}
\allowdisplaybreaks

\newtheorem{theorem}{Theorem}[section]

\newtheorem{lemma}[theorem]{Lemma}
\newtheorem{remark}[theorem]{Remark}
\newtheorem{assumption}[theorem]{Assumption}

\newtheorem{example}[theorem]{Example}

\numberwithin{equation}{section}
\numberwithin{figure}{section}

\begin{document}

\begin{sloppypar}
\setlength\arraycolsep{2pt}
\date{\today}

\title{A topological derivative approach to a $3$D inverse acoustic obstacle scattering problem in the time domain}
\author{Shutong Hou$^{1}$, Yunxin Gao$^{2}$, Haibing Wang$^{2,}$\footnote{Corresponding author, E-mail: hbwang@seu.edu.cn}
\\$^1$School of Mathematics and Statistics, Central China Normal University, \\
Wuhan 430079, P. R. China\;
\\$^2$School of Mathematics, Southeast University, Nanjing 210096, P. R. China\,
\\E-mail: sthou@ccnu.edu.cn, 230268275@seu.edu.cn, hbwang@seu.edu.cn
}

\maketitle
\begin{abstract}
We investigate an inverse acoustic obstacle scattering problem in the time domain. We focus on the three-dimensional case in a homogeneous medium using a single near-field measurement, and a topological derivative method is studied. The topological derivative quantifies the asymptotic behavior of a shape functional associated with the inverse scattering problem under small domain perturbations. To derive an explicit formula for the topological derivative, we establish asymptotic expansions of the shape functional for domains containing infinitesimal holes. The resulting expression is given by a temporal integral involving the wave field for a reference model and an inward-propagating adjoint field. The topological derivative exhibits a pronounced contrast between the interior and exterior of the scatterer, enabling the reconstruction of a single obstacle without prior geometric information and providing partial reconstructions in configurations involving multiple obstacles. When partial prior information about the scatterer is available, the reconstruction can be further improved. Three-dimensional numerical examples demonstrate the effectiveness and computational efficiency of the proposed method.



\end{abstract}

\section{Introduction}
\label{sec:intro}
Three-dimensional imaging in acoustic scattering plays a fundamental role in a wide range of applications, including sonar detection, medical imaging, nondestructive testing, and geophysical exploration. Mathematically, this task can be formulated as an inverse scattering problem, which aims to reconstruct the geometric characteristics of unknown scatterers, such as their locations, sizes, and shapes, from measurements of scattered wave fields. Depending on the physical configuration, the scatterers may consist of impenetrable obstacles or penetrable inhomogeneous media.

Time-domain acoustic scattering problems and the associated inverse problems can be transformed into frequency-domain formulations when time-harmonic incident waves are considered, and the latter setting has been extensively studied \cite{C-K2019}. Nevertheless, transient wave measurements can provide richer information than data collected at a single frequency. Although the direct scattering problem in the time domain is well understood, the corresponding inverse problem is relatively less explored due to its nonlinearity and ill-posedness. Research efforts have been devoted to establishing uniqueness and conditional stability results, as well as developing reconstruction methods under suitable geometric and analytical assumptions. Fundamental uniqueness results for inverse hyperbolic problems have been established using the boundary control method \cite{Belishev2007}. Meanwhile, approaches based on Carleman estimates have yielded powerful uniqueness and stability results for coefficient and boundary identification problems \cite{B-Y2017, K-T2004}. The uniqueness in reconstructing an obstacle with Neumann boundary conditions from near-field measurements has been established \cite{Isakov2008}. These developments provide an analytical foundation for determining whether transient boundary or far-field measurements uniquely identify an obstacle or an underlying acoustic medium, and under what conditions such a reconstruction is stable. Despite these advances, several fundamental questions remain unresolved. In particular, whether an obstacle can be uniquely identified from a finite number of incident waves without prior knowledge of its location remains open in general settings.

For numerically reconstructing obstacles, methods such as Kirchhoff migration and reverse-time migration have been widely used in engineering applications \cite{Yilmaz2001}. Iterative optimization methods constitute another important class of reconstruction approaches, typically formulated as the minimization of a misfit functional that quantifies the discrepancy between measured data and simulated scattered fields \cite{D-S-Z2026,Z-D-M2021}. Although iterative optimization methods can yield accurate reconstructions, they often require a suitable initial guess. Moreover, the need to repeatedly solve the direct scattering problem incurs substantial computational costs, particularly in three-dimensional time-domain settings. To reduce this burden, various qualitative methods based on indicator functions have been developed. These methods construct an indicator from measured data and evaluate it at sampling points in the imaging region; the resulting quantity typically exhibits different behavior depending on whether the sampling point lies inside or outside the scatterer. Representative approaches include the linear sampling method \cite{C-M-S2021, G-H-H-L-L2016}, the factorization method \cite{C-H-L2019}, and the probe method \cite{B-P2009}.

Topological derivative methods provide another efficient, non-iterative framework for inverse scattering problems \cite{S-Z1999, N-S2020}. In a typical imaging setting, the cost functional measures the discrepancy between the measured data and the scattering response produced by introducing a small inclusion at a sampling point in the imaging region. The topological derivative then characterizes the first-order variation of this functional as the size of the inclusion tends to zero. Topological derivative methods have been widely applied to frequency-domain inverse acoustic scattering problems \cite{Feijoo2004, C-R2008}. For time-domain inverse boundary value problems governed by the acoustic wave equation, the topological derivative can be represented in terms of a temporal convolution between the incident wave field and an auxiliary adjoint field \cite{Bonnet2006}. In that formulation, the adjoint field satisfies a homogeneous interior initial-boundary value problem, with Neumann boundary data determined by the discrepancy between the measured data and the model prediction. Moreover, topological derivative formulas for hyperbolic problems involving various cost functionals were derived in \cite{A-T-V2008} through topological sensitivity analysis, with particular consideration given to inhomogeneous wave equations subject to homogeneous initial and boundary conditions.

In this paper, we propose a topological derivative method for time-domain inverse acoustic obstacle scattering. The inverse problem is reformulated as a shape optimization problem associated with a Neumann boundary value problem in a homogeneous medium, and the topological derivative of the resulting shape functional is used as an imaging indicator. To derive an explicit expression for the topological derivative, we combine an adjoint field formulation with an asymptotic analysis of the wave field. In contrast to the boundary-driven adjoint formulation described above, the proposed adjoint problem incorporates the data mismatch through a source term supported on the observation surface. The validity and computational efficiency of the proposed method are demonstrated through three-dimensional numerical experiments.

The main contribution of this work is the development of an effective reconstruction algorithm for time-domain inverse acoustic obstacle scattering. The formulation of the inverse problem and the construction of the adjoint field distinguish the proposed approach from existing topological derivative methods. Unlike previous topological derivative approaches to acoustic scattering that require the incident field to satisfy the wave equation in the background medium, the present method accommodates a broader class of incident fields. When the incident field does satisfy the wave equation, the resulting topological derivative reduces to the corresponding form obtained in previous studies. The proposed method is non-iterative and computationally efficient and can reconstruct a scatterer from a single measurement without prior geometric information. Compared with frequency-domain formulations, the time-domain adjoint field provides a direct representation of transient acoustic wave propagation. In particular, the adjoint field takes the form of an inward-propagating spherical wave, reflecting the finite propagation speed of acoustic waves. The proposed framework combines shape optimization, infinitesimal geometric perturbations, and time-domain wave propagation within a unified reconstruction procedure. Moreover, when partial information about the scatterer is available, the reconstruction can be further improved.

The remainder of this paper is organized as follows. Section \ref{sec:Forward and inverse scattering problems} introduces the direct scattering model and formulates the corresponding inverse problem as a constrained shape optimization problem. In Section \ref{sec:expression of the topological derivative}, we derive an explicit expression for the topological derivative in a homogeneous medium. Section \ref{sec:Reconstruction schemes} presents practical reconstruction schemes based on the topological derivative. Section \ref{sec:Numerical experiment} reports numerical experiments that demonstrate the performance of the proposed method. Finally, Section \ref{sec:Conclusion} presents the conclusions.

\section{Formulations of direct and inverse scattering problems}
\label{sec:Forward and inverse scattering problems}

In this section, we formulate the direct scattering problem and the corresponding inverse problem.

Let $\{\Omega_l\}_{l=1}^L$ be a scatterer consisting of $L$ sound-hard obstacles $\Omega_l,\,l=1,\,\ldots,\,L$, where each obstacle is a bounded and simply connected domain in $\mathbb R^3$. Assume that
\begin{equation*}
    \overline{\Omega}_i \cap \overline{\Omega}_j =\emptyset, \quad i\neq j,\ 1 \leq i,\,j \leq L.
\end{equation*}
Define $\Omega:= \bigcup_{l=1}^{L}\Omega_l$. The time-domain acoustic scattering problem is described by an exterior initial-boundary value problem for the wave equation. More precisely, given an incident wave $u^i (\boldsymbol{x},\,t)$, the corresponding scattered field $u^s(\boldsymbol{x},\,t)$ satisfies
\begin{equation}
    \left\{
\begin{aligned}
& \partial_t^2 u^s=c^{2}\Delta u^s &\ \ \   & \mathrm{in}\  (\mathbb{R}^3\setminus \overline{\Omega})\times(0,\,T), \\
& \partial_{\boldsymbol{\nu}} u^s = -\partial_{\boldsymbol{\nu}} u^i  &\ \ \  & \mathrm{on} \ \partial \Omega \times(0,\,T),  \\
& u^s(\boldsymbol{x},\,0)=\partial_t u^s(\boldsymbol{x},\,0)=0  &\ \ \  & \mathrm{in}\  \mathbb{R}^3\setminus \overline{\Omega},
\end{aligned}
\right.
\label{eq:wave equation}
\end{equation}
where $c>0$ denotes the sound speed and $\boldsymbol{\nu}$ is the unit normal vector on $\partial\Omega$ pointing into $\Omega$. The total field is defined by
\begin{equation*}
    u(\boldsymbol{x},\,t) := u^i(\boldsymbol{x},\,t)+u^s(\boldsymbol{x},\,t), \quad (\boldsymbol{x},\,t) \in (\mathbb{R}^3\setminus \overline{\Omega})\times(0,\,T).
\end{equation*}

The forward problem consists of solving \eqref{eq:wave equation} for the scattered field $u^s$ when the obstacle $\Omega$ and the incident wave $u^i$ are given. The well-posedness of time-domain scattering, under suitable regularity assumptions on the boundary and the incident wave, has been established through space-time variational formulations and the retarded boundary integral equation method; see, for instance, \cite{Sauter2017, B-H1986, Sayas2016}.

\begin{figure}[htbp]
   \centering
   \includegraphics[width=5cm, angle=0]{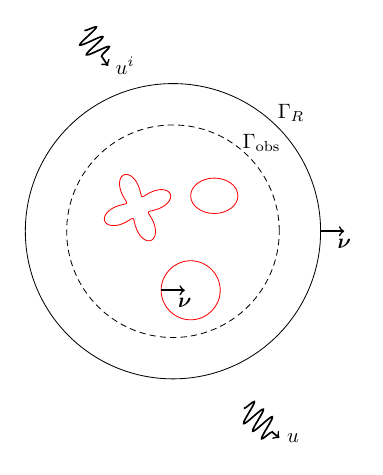}
   \caption{A two-dimensional illustration of the scattering model. The red lines indicate the boundaries of obstacles.}
\label{fig:geometry}
\end{figure}

Let $B_R:=B(\boldsymbol{0},\,R)$ be a sufficiently large ball containing $\overline{\Omega}$, and denote its boundary by $\Gamma_R$. Let $\Gamma_{\mathrm{obs}}$ denote the observation surface on which the wave field is measured. The geometric configuration is illustrated in Figure \ref{fig:geometry}. We are then concerned with the following inverse problem.

\medskip
\noindent\textbf{Inverse Problem: }Reconstruct the shape, size, and location of the scatterer $\Omega$, given the single near-field measurement data $u_{\mathrm{obs}}(\boldsymbol{x},\,t)$ for $(\boldsymbol{x},\,t) \in \Gamma_{\mathrm{obs}}\times(0,\,T)$.
\medskip

We recast the reconstruction of $\Omega$ as a shape optimization problem by considering a least-squares cost functional of the form
\begin{equation}
J(\mathbb{R}^3 \setminus \overline{\Omega};\,u) :=\frac{1}{2} \int_0^T \int_{\Gamma_{\mathrm{obs}}} \big| u(\boldsymbol{y},\,t)-u_{\mathrm{obs}}(\boldsymbol{y},\,t) \big|^2 ds(\boldsymbol{y})dt.
\label{eq:J1}
\end{equation}
When no ambiguity arises, we simply write $J(\mathbb{R}^3\setminus\overline{\Omega};\,u)$ as $J(\mathbb{R}^3\setminus\overline{\Omega})$.

\section{Derivation of the topological derivative}
\label{sec:expression of the topological derivative}
In this section, we derive an explicit formula for the topological derivative of the cost functional, which characterizes its leading-order variation induced by the introduction of an infinitesimal obstacle into the computational domain. In particular, a negative topological derivative at a sampling point indicates that introducing a sufficiently small obstacle at that
location decreases the cost functional. Consequently, regions where the topological derivative attains pronounced negative values are regarded as potential locations of the
unknown scatterer. This observation provides the basis for using the topological derivative as an imaging indicator in the subsequent reconstruction procedure.

We first introduce the topological derivative for a general domain $\mathcal{R} \subset \mathbb{R}^3$. Let $B_{\epsilon}(\boldsymbol{x}) :=B(\boldsymbol{x},\,\epsilon)$ be a ball of radius $\epsilon>0$ centered at $\boldsymbol{x}\in\mathcal{R}$, and define the perturbed domain by $\mathcal{R}_\epsilon :=\mathcal{R}\setminus \overline{B_{\epsilon}(\boldsymbol{x})}$.
The topological derivative of a shape functional $J(\mathcal{R})$ at $\boldsymbol{x}$ is defined by
\begin{equation}
\mathscr{T}(\boldsymbol{x}, \,\mathcal{R}):= \lim\limits_{\epsilon \to 0^+} \frac{J(\mathcal{R}_\epsilon)- J(\mathcal{R})}{f(\epsilon)}, \quad \boldsymbol{x}\in \mathcal{R},
\label{eq:topological derivative}
\end{equation}
provided that the limit exists, where $f(\epsilon)>0$ is a first-order correction function satisfying $\lim\limits_{\epsilon\to 0^+}f(\epsilon)=0$. The function $f$ is chosen so that the limit in \eqref{eq:topological derivative} is finite and nonzero. Equivalently, the functional admits the asymptotic expansion
\begin{equation*}
J(\mathcal{R}_\epsilon) = J(\mathcal{R}) + f(\epsilon)\mathscr{T}(\boldsymbol{x},\mathcal{R}) +
o\bigl(f(\epsilon)\bigr),
\quad \epsilon\to0^+.
\end{equation*}
For the functional \eqref{eq:J1}, we take $\mathcal{R}=\mathbb{R}^3 \setminus \overline{\Omega}$. In particular, in the absence of prior geometric information about the scatterer, we adopt the obstacle-free reference configuration $\mathcal{R}=\mathbb{R}^3$.

Before deriving an explicit expression for the topological derivative, we impose the following regularity, causality, and geometric assumptions.
\begin{assumption}
\label{ass:assumption}
\noindent 

\begin{enumerate}
\item The total field $u$ is sufficiently regular, namely, $u \in C^3([0,\,T];\, C^3(\mathcal{R}))$. Such regularity follows from appropriate smoothness and compatibility conditions on the incident field $u^i$ and the obstacle boundary. In particular, we impose sufficient temporal regularity of the Neumann data, for example, $\partial_{\boldsymbol{\nu}} u^i \in C^{\infty}( [0,\,T]; \, H^{-1/2}(\partial \Omega))$. Moreover, the incident field $u^i$ is causal, with temporal support contained in $[0,\,+\infty)$.

\item The observation surface does not intersect the scatterer, i.e., $\overline{\Omega} \cap \Gamma_\mathrm{obs} = \emptyset$. Furthermore, let $R$ be chosen sufficiently large such that $\overline\Omega \cup \Gamma_{\mathrm{obs}} \cup \overline{B_{2\rho}(\boldsymbol{x_0})} \subset B_{R-cT}(\boldsymbol{0}),$
where $\overline{B_{2\rho}(\boldsymbol{x_0})}$ denotes the closed ball of radius $2\rho$ centered at $\boldsymbol{x_0} \in \mathcal{R}$. By the finite propagation speed, waves scattered from $\Omega$ and $B_{\epsilon}(\boldsymbol{x})$ cannot reach $\Gamma_R$ during the time interval $(0,\,T)$. Consequently, the corresponding scattered field vanishes on $\Gamma_R$ and in the exterior of $B_R$ throughout this time interval.
\end{enumerate}
\end{assumption}

After introducing $B_{\epsilon}(\boldsymbol{x})$ into the reference domain $\mathcal{R}$, the perturbed scattered field $u^s_\epsilon$ satisfies
\begin{equation}
    \left\{
\begin{aligned}
& \partial_t^2 u^s_\epsilon - c^{2}\Delta u^s_\epsilon =0
&\quad&
\mathrm{in}\ \mathcal{R}_\epsilon \times(0,\,T), \\
& \partial_{\boldsymbol{\nu}} u^s_\epsilon
= -\partial_{\boldsymbol{\nu}} u^i
&\quad&
\mathrm{on}\ (\partial \Omega \cup \partial B_\epsilon(\boldsymbol{x}))\times(0,\,T), \\
& u^s_\epsilon(\boldsymbol{y},\,0)
=\partial_t u^s_\epsilon(\boldsymbol{y},\,0)=0
&\quad&
\mathrm{in}\ \mathcal{R}_\epsilon,
\end{aligned}
\right.
\label{eq:perturbed scattered wave}
\end{equation}
where $\boldsymbol{\nu}$ denotes the unit outward normal to $\mathcal R_\epsilon$. In particular, one has
\begin{equation*}
    \boldsymbol{\nu}(\boldsymbol{y})
    =
    -\frac{\boldsymbol{y}-\boldsymbol{x}}
    {|\boldsymbol{y}-\boldsymbol{x}|},
    \qquad
    \boldsymbol{y}\in\partial B_\epsilon(\boldsymbol{x}).
\end{equation*}
Define the perturbed total field by $u_\epsilon := u^i+u^s_\epsilon$. For $0<\epsilon<\rho/2$, the perturbation $w_\epsilon:=u_\epsilon-u$ satisfies
\begin{equation}
    \left\{
\begin{aligned}
& \partial_t^2 w_\epsilon-c^2\Delta w_\epsilon=0 & \quad & \mathrm{in}\ \mathcal{R}_\epsilon \times (0,\,T), \\
& \partial_{\boldsymbol{\nu}} w_\epsilon=0 & \quad & \mathrm{on}\ \partial\Omega\times(0,\,T), \\
& \partial_{\boldsymbol{\nu}} w_\epsilon = -\partial_{\boldsymbol{\nu}}u & \quad & \mathrm{on} \ \partial B_\epsilon(\boldsymbol{x}_0) \times(0,\,T), \\
& w_\epsilon(\boldsymbol{y},0)=\partial_t w_\epsilon(\boldsymbol{y},0)=0 & \quad & \mathrm{in} \ \mathcal{R}_\epsilon.
\end{aligned}
\right.
\label{eq:small-obstacle-wave}
\end{equation}

To characterize the asymptotic behavior of $w_\epsilon$ as $\epsilon\to 0^+$, we first establish a uniform trace estimate, which plays a key role in the
subsequent topological sensitivity analysis.

\begin{lemma}[Uniform trace estimate]
\label{lem:uniform trace estimate}
Let $D\subset\mathbb R^3$ be an open set and fix $\boldsymbol{x}_0\in D$. Choose $\rho>0$ such that $\overline{B_{2\rho}(\boldsymbol{x}_0)}\subset D$. For $0<\epsilon<\rho/2$, set $D_\epsilon :=D\setminus\overline{B_\epsilon(\boldsymbol{x}_0)}$. Then there exists a constant $C>0$, independent of $\epsilon$, such that
\begin{equation}
\| \phi \|_{L^2(\partial B_\epsilon(\boldsymbol{x}_0))} \leq C\epsilon^{1/2} \| \phi \|_{H^1(D_\epsilon)},
\qquad \forall\, \phi \in H^1(D_\epsilon).
\label{eq:small-obstacle-uniform-trace}
\end{equation}
\end{lemma}

\begin{proof}
Let $A_\epsilon := B_{2\epsilon}(\boldsymbol{x}_0) \setminus \overline{B_\epsilon(\boldsymbol{x}_0)}$.
By scaling the trace inequality on $A_\epsilon$, we obtain
\begin{equation}
\|\phi\|_{L^2(\partial B_\epsilon(\boldsymbol{x}_0))}^2 \leq
C\left(
\epsilon^{-1}
\|\phi\|_{L^2(A_\epsilon)}^2 + \epsilon \|\nabla\phi\|_{L^2(A_\epsilon)}^2 \right).
\label{eq:annular-trace}
\end{equation}
Using the uniform Sobolev estimate
\begin{equation*}
\|\phi\|_{L^6(D_\epsilon)}
\leq C\|\phi\|_{H^1(D_\epsilon)},
\end{equation*}
together with H\"older's inequality and $|A_\epsilon|=O(\epsilon^3)$, it follows that
\begin{equation}
\| \phi \|_{L^2(A_\epsilon)}^2 \leq |A_\epsilon|^{2/3} \| \phi \|_{L^6(A_\epsilon)}^2 
\leq C \epsilon^2 \| \phi \|_{H^1(D_\epsilon)}^2.
\label{eq:annulus-l2}
\end{equation}
Combining \eqref{eq:annular-trace} and \eqref{eq:annulus-l2} yields \eqref{eq:small-obstacle-uniform-trace}.
\end{proof}

Building on Lemma~\ref{lem:uniform trace estimate}, we establish the following local asymptotic estimates for $w_\epsilon$.

\begin{lemma}
\label{lem:small-neumann-obstacle}
Suppose that Assumption~\ref{ass:assumption} holds. Fix $\boldsymbol{x}_0\in\mathcal{R} \setminus\Gamma_{\mathrm{obs}}$, and choose $\rho>0$ so that $\overline{B_{2\rho} (\boldsymbol{x}_0)} \subset \mathcal{R}\setminus\Gamma_{\mathrm{obs}}$. Then, for sufficiently small $\epsilon>0$, there exists a constant $C>0$ such that
\begin{align}
& \left\| \epsilon^{-1} w_\epsilon(\boldsymbol{x}_0+\epsilon\boldsymbol{z},t)
-\frac{1}{2} \nabla u(\boldsymbol{x}_0,t) \cdot \boldsymbol{z} \right\|_{L^2(\mathbb{S}^2\times(0,\,T))}
 \leq C\epsilon, \label{eq:small-obstacle-trace} \\
& \|w_\epsilon\|_{L^2(\Gamma_{\mathrm{obs}}\times(0,\,T))} \leq C\epsilon^{5/2}.
\label{eq:small-obstacle-observation}
\end{align}
Here, $\mathbb{S}^2$ denotes the unit sphere, and $C$ is independent of $\epsilon$.
\end{lemma}

\begin{proof}
We divide the proof into four steps.

\medskip
\noindent
\textbf{Step 1. Construction of the dominant part of $w_\epsilon$.}

By the finite propagation speed of waves, we work on the truncated domain $\mathcal{R}^R_\epsilon:=\mathcal{R}_\epsilon \cap B_R$. For convenience, we set
\begin{equation*}
    a(t) :=\nabla u(\boldsymbol{x}_0,\,t), \quad \mathcal{L} :=\partial_t^2 - c^2 \Delta.
\end{equation*}
Choose $\chi \in C_c^\infty(B_{2\rho}(\boldsymbol{x_0}))$ with $\chi=1$ on $B_\rho(\boldsymbol{x_0})$, and define
\begin{equation}
W_\epsilon(\boldsymbol{y},t) := \frac{\epsilon^3}{2}\, \chi(\boldsymbol{y}) 
\frac{a(t)\cdot(\boldsymbol{y}-\boldsymbol{x}_0)}{|\boldsymbol{y}-\boldsymbol{x}_0|^3}.
\label{eq:W_epsilon}
\end{equation}
The uncut dipole field is harmonic away from $\boldsymbol{x}_0$. Moreover, as $\boldsymbol{\nu}(\boldsymbol{x}_0+\epsilon\boldsymbol{z}) = -\boldsymbol{z}$ for $\boldsymbol{z}\in\mathbb{S}^2$,
a direct computation gives
\begin{equation*}
\partial_{\boldsymbol{\nu}} W_\epsilon(\boldsymbol{x}_0+\epsilon\boldsymbol{z},t)
= a(t)\cdot\boldsymbol{z}.
\end{equation*}
Thus, $W_\epsilon$ reproduces the leading-order Neumann data on $\partial\Omega$. The remainder $e_\epsilon :=w_\epsilon-W_\epsilon$ satisfies
\begin{equation}
    \left\{
\begin{aligned}
& \partial_t^2 e_\epsilon - c^2 \Delta e_\epsilon  = F_\epsilon & \quad   & \mathrm{in}\  \mathcal{R}_\epsilon \times(0,\,T), \\
& \partial_{\boldsymbol{\nu}} e_\epsilon = 0  & \quad  & \mathrm{on} \ \partial \Omega \times(0,\,T),  \\
& \partial_{\boldsymbol{\nu}} e_\epsilon = g_\epsilon  & \quad  & \mathrm{on} \ \partial B_\epsilon(\boldsymbol{x_0}) \times(0,\,T),  \\
& e_\epsilon(\boldsymbol{x},\,0)=\partial_t e_\epsilon(\boldsymbol{x},\,0)=0  & \quad  & \mathrm{in}\  \mathcal{R}_\epsilon,
\end{aligned}
\right.
\label{eq:e_epsilon}
\end{equation}
with
\begin{equation*}
 F_\epsilon :=-\mathcal LW_\epsilon, \quad   g_\epsilon(\boldsymbol{x_0} + \epsilon z,\,t) := \big( \nabla u(\boldsymbol{x_0} + \epsilon z,\,t) - a(t) \big) \cdot z.
\end{equation*}

Next, we derive uniform estimates for $F_\epsilon$ and $g_\epsilon$, which will be used to control the remainder $e_\epsilon$ as $\epsilon \to 0^+$.

From the definition of $g_\epsilon$, using Taylor's formula yields 
\begin{equation*}
\nabla u(\boldsymbol{x_0}+\epsilon \boldsymbol{z},\, t) - \nabla u(\boldsymbol{x_0},t) = \epsilon \int_0^1 D_x^2 u(\boldsymbol{x_0}+ s\epsilon \boldsymbol{z},\, t) \, \boldsymbol{z} \, ds,
\end{equation*}
where $D_x^2u=(\partial_{x_i}\partial_{x_j}u)_{i,\,j=1}^3$ denotes the Hessian matrix of $u$ with respect to the spatial variables.

By the regularity assumed for $u$, we have 
\begin{equation*}
|g_\epsilon(\boldsymbol{x_0}+\epsilon z,t)| \leq C \epsilon, \quad |\partial_t g_\epsilon(\boldsymbol{x_0}+\epsilon z,t)| \leq C \epsilon.
\end{equation*}
Here and throughout the proof, $C>0$ denotes a generic constant, whose value may vary from line to line but remains independent of $\epsilon$. Note that $|\partial B_\epsilon|=4\pi\epsilon^2$, we have
\begin{equation*}
\|g_\epsilon\|_{W^{1,\,1}(0,\,T;\, L^2(\partial B_\epsilon(\boldsymbol{x_0})))}  \leq C \epsilon^2.
\end{equation*}
Here, for a Banach space $X$, the norm on $W^{1,\,1}(0,\,T;\, X)$ is defined by
\begin{equation*}
\|f\|_{W^{1,\,1}(0,\,T;\, X)} := \int_0^T \big( \|f(\cdot,\,t)\|_X + \|\partial_t f(\cdot,\,t)\|_X \big) \,dt, \quad f\in W^{1,1}(0,\,T;\, X).
\end{equation*}

Since the spatial derivatives of the cut-off function $\chi$ are supported in $B_{2\rho}(\boldsymbol{x}_0) \setminus \overline{B_\rho(\boldsymbol{x}_0)}$. It follows from the definition of $W_\epsilon$ that
\begin{equation*}
\|\Delta W_\epsilon\|_{W^{1,1}(0,\,T;\, L^2(\mathcal{R}^R_\epsilon))} \leq C\epsilon^3.
\end{equation*}
Moreover, for $j=2,3$, the regularity of $u$ implies that $a^{(j)}(t)$ is uniformly bounded, and the radial integration gives
\begin{equation*}
\|\partial_t^j W_\epsilon(\cdot,\,t)\|_{L^2(\mathcal{R}^R_\epsilon)}^2 \leq C\epsilon^6 \int_\epsilon^{2\rho}r^{-2}\,dr \leq C\epsilon^5.
\end{equation*}
Therefore, we have
\begin{equation*}
\|F_\epsilon\|_{W^{1,\,1}(0,\,T;\, L^2(\mathcal{R}^R_\epsilon))} \leq C\epsilon^{5/2}.
\end{equation*}

\medskip
\noindent
\textbf{Step 2. Energy estimate for the remainder $e_\epsilon$.}

Define
\begin{equation}
V_\epsilon := \{\phi\in H^1(\mathcal{R}^R_\epsilon):\, \phi|_{\Gamma_R}=0\}, \qquad \|\phi\|_{V_\epsilon} := \|\nabla\phi\|_{L^2(\mathcal{R}^R_\epsilon)}.
\end{equation}
The weak formulation of \eqref{eq:e_epsilon} reads as
\begin{equation}
\langle \partial_t^2e_\epsilon,\, \phi \rangle + c^2\int_{\mathcal{R}^R_\epsilon} \nabla e_\epsilon \cdot \nabla \phi\,dy
=\langle Q_\epsilon(t),\, \phi\rangle, \quad \forall \phi \in V_\epsilon,
\end{equation}
where
\begin{equation*}
\langle Q_\epsilon(t),\, \phi\rangle :=\int_{\mathcal{R}^R_\epsilon} F_\epsilon(y,\,t) \phi(y) \,dy
+c^2 \int_{\partial B_\epsilon(\boldsymbol{x_0})} g_\epsilon(y,\,t) \phi(y) \,ds, \quad t\in (0,\,T).
\end{equation*}

Using the uniform Poincar\'e inequality
\begin{equation}
\| \phi \|_{H^1(\mathcal{R}^R_\epsilon)} \leq C\| \phi \|_{V_\epsilon},
\label{eq:poincare}
\end{equation}
together with Lemma \ref{lem:uniform trace estimate}, we obtain
\begin{equation*}
\begin{aligned}
|\langle Q_\epsilon(t),\, \phi\rangle| &\leq \|F_\epsilon(t)\|_{L^2(\mathcal{R}^R_\epsilon)} \|\phi\|_{L^2(\mathcal{R}^R_\epsilon)}
+ c^2 \|g_\epsilon(t)\|_{L^2(\partial B_\epsilon)} \|\phi\|_{L^2(\partial B_\epsilon)} \\
&\leq C\left(\|F_\epsilon(t)\|_{L^2(\mathcal{R}^R_\epsilon)}+\epsilon^{1/2}\|g_\epsilon(t)\|_{L^2(\partial B_\epsilon)}\right)\|\phi\|_{V_\epsilon}.
\end{aligned}
\end{equation*}
It follows that
\begin{equation*}
\| Q_\epsilon(t) \|_{V_\epsilon'}  \leq 
C\left( \|F_\epsilon(t)\|_{L^2(\mathcal{R}^R_\epsilon)} + \epsilon^{1/2} \|g_\epsilon(t)\|_{L^2(\partial B_\epsilon)} \right),
\end{equation*}
where $V_\epsilon'$ denotes the dual space of $V_\epsilon$. The same estimate applied to the temporal derivative of $Q_\epsilon$ gives
\begin{equation}
\|Q_\epsilon\|_{W^{1,\,1}(0,\,T;\, V_\epsilon')}  \leq C\Big(\|F_\epsilon\|_{W^{1,\,1}(0,\,T;\, L^2(\mathcal{R}^R_\epsilon))}
+\epsilon^{1/2} \|g_\epsilon\|_{W^{1,\,1}(0,\,T;\, L^2(\partial B_\epsilon))} \Big) 
\leq C\epsilon^{5/2}.
\label{eq:Q_epsilon estimate}
\end{equation}

We define the energy associated with the remainder $e_\epsilon$ by
\begin{equation*}
\mathscr E_\epsilon(t) := \frac{1}{2}\| \partial_t e_\epsilon(t) \|_{L^2(\mathcal{R}^R_\epsilon)}^2 + 
\frac{c^2}{2}\| \nabla e_\epsilon(t) \|_{L^2(\mathcal{R}^R_\epsilon)}^2.
\end{equation*}
It follows that
\begin{equation*}
\frac{d}{dt} \mathscr E_\epsilon(t) = \langle Q_\epsilon(t),\,\partial_t e_\epsilon(t) \rangle.
\end{equation*}
Since $\mathscr{E}_\epsilon(0)=0$, integration in time and integration by parts in the duality pairing yield
\begin{equation}
\mathscr E_\epsilon(t) = \int_0^t \langle Q_\epsilon(s),\, \partial_s e_\epsilon(s) \rangle\,ds
= \langle Q_\epsilon(t),\, e_\epsilon(t) \rangle - \int_0^t \langle \partial_s Q_\epsilon(s), \, e_\epsilon(s) \rangle \,ds.
\label{eq:E integral}
\end{equation}

Set 
\begin{equation*}
M_\epsilon :=\sup_{0< t< T} \sqrt{ \mathscr E_\epsilon(t) }.
\end{equation*}
By the definition of $\mathscr{E}_\epsilon$, we have
\begin{equation}
\|e_\epsilon(t)\|_{V_\epsilon} = \| \nabla e_\epsilon(t) \|_{L^2(\mathcal{R}^R_\epsilon)} \leq \frac{\sqrt{2}}{c} M_\epsilon
\label{eq:e_epsilon estimate}
\end{equation}
for all $t\in(0,\,T)$. Combining \eqref{eq:E integral} and \eqref{eq:e_epsilon estimate} gives
\begin{equation*}
\mathscr E_\epsilon(t) \leq \frac{\sqrt{2}}{c} M_\epsilon
\Big( \|Q_\epsilon(t)\|_{V_\epsilon'} +\int_0^T \|\partial_sQ_\epsilon(s)\|_{V_\epsilon'}\,ds \Big).
\end{equation*}
Taking the supremum over $t\in(0,\,T)$ yields
\begin{equation}
M_\epsilon \leq C \left( \|Q_\epsilon\|_{L^\infty(0,\,T;\, V_\epsilon')} + \| \partial_t Q_\epsilon \|_{L^1(0,\,T;\, V_\epsilon')} \right).
\label{eq:M_epsilon estimate}
\end{equation}
Using the temporal embedding $W^{1,1}(0,\,T;\, V_\epsilon') \hookrightarrow C([0,\,T];\, V_\epsilon')$, it follows that
\begin{equation*}
\| Q_\epsilon \|_{L^\infty(0,\,T;\, V_\epsilon')} \leq C \|Q_\epsilon\|_{W^{1,\,1}(0,\,T;\, V_\epsilon')}.
\end{equation*}
Therefore, by \eqref{eq:Q_epsilon estimate} and \eqref{eq:M_epsilon estimate}, we have
\begin{equation}
M_\epsilon \leq C\epsilon^{5/2}.
\label{eq:M_epsilon C 5d2}
\end{equation}
Combining \eqref{eq:poincare}, \eqref{eq:e_epsilon estimate} and \eqref{eq:M_epsilon C 5d2} yields
\begin{equation}
\|e_\epsilon\|_{L^\infty(0,\,T;\, H^1(\mathcal{R}^R_\epsilon))} \leq C\epsilon^{5/2}.
\label{eq:final e_epsilon estimate}
\end{equation}

\medskip
\noindent
\textbf{Step 3. Rescaled asymptotics on the obstacle boundary.}

Fix $L>1$ and assume that $\epsilon L < \rho$. Define
\begin{equation*}
v_\epsilon(\boldsymbol{z},\,t) := \epsilon^{-1} w_\epsilon (\boldsymbol{x_0} + \epsilon \boldsymbol{z},\, t), \quad
v_0(\boldsymbol{z},\,t) := \frac{1}{2} \frac{\nabla u(\boldsymbol{x_0},\, t) \cdot \boldsymbol{z}}{|\boldsymbol{z}|^3}.
\end{equation*}
Let $A_L := B_L(\boldsymbol{0}) \setminus \overline{B_1(\boldsymbol{0})}$. Since $\chi \equiv 1$ on $B_\rho(\boldsymbol{x}_0)$, one has
\begin{equation*}
v_\epsilon(\boldsymbol{z},\,t) - v_0(\boldsymbol{z},\,t) = \epsilon^{-1} e_\epsilon( \boldsymbol{x}_0 +\epsilon\boldsymbol{z},\,t),
\quad \boldsymbol{z} \in A_L.
\end{equation*}
Writing $A_{\epsilon,\,L}=\boldsymbol{x_0}+\epsilon A_L$, a change of variables gives
\begin{equation*}
\| v_\epsilon(\cdot,\,t) - v_0(\cdot,\,t) \|_{L^2(A_L)} = \epsilon^{-5/2} \|e_\epsilon(\cdot,\,t) \|_{L^2(A_{\epsilon,\,L})}.
\end{equation*}
By H\"older's inequality, the Sobolev embedding, and \eqref{eq:final e_epsilon estimate}, there exists a positive constant $C_L$ such that
\begin{equation*}
\|v_\epsilon(\cdot,\,t)-v_0(\cdot,\,t)\|_{L^2(A_L)} \leq C_L\epsilon^{-3/2} \|e_\epsilon(\cdot,\,t)\|_{L^6(\mathcal{R}^R_\epsilon)}
\leq C_L\epsilon
\end{equation*}
and
\begin{equation*}
\| \nabla_{\boldsymbol{z}} (v_\epsilon-v_0)(\cdot,\,t) \|_{L^2(A_L)}
= \epsilon^{-3/2} \| \nabla e_\epsilon(\cdot,\,t) \|_{L^2(A_{\epsilon,\,L})} \leq C_L\epsilon
\end{equation*}
for almost every $t\in(0,\,T)$. Consequently, it follows that
\begin{equation*}
\| v_\epsilon-v_0 \|_{L^\infty(0,\,T;\, H^1(A_L))} \leq C_L\epsilon.
\end{equation*}
Applying the trace theorem on $A_L$ gives
\begin{equation*}
\|v_\epsilon-v_0\|_{L^\infty(0,\,T;\, L^2(\mathbb S^2))} \leq C \epsilon.
\end{equation*}
Consequently, we obtain \eqref{eq:small-obstacle-trace}, noting that $v_0(\boldsymbol{z},\,t) = \frac{1}{2} \nabla u(\boldsymbol{x}_0,\,t) \cdot \boldsymbol{z},\, \boldsymbol{z} \in \mathbb{S}^2$.

\medskip
\noindent
\textbf{Step 4. Estimate on the observation surface.}

Since $\Gamma_{\mathrm{obs}}$ is separated from $\boldsymbol{x}_0$ and $\operatorname{supp}\chi$, we choose a fixed bounded Lipschitz neighborhood $N$ of $\Gamma_{\mathrm{obs}}$ such that $\Gamma_{\mathrm{obs}} \subset N, \, \overline{N} \subset \mathcal{R}^R_\epsilon$ for all sufficiently small $\epsilon$ and $\overline{N} \cap \operatorname{supp} \chi = \emptyset$. By the definition of $W_\epsilon$, we have $W_\epsilon=0$ and $w_\epsilon=e_\epsilon$ in $N\times(0,\,T)$. By the trace theorem on $\Gamma_{\mathrm{obs}}$, we obtain
\begin{equation*}
\|w_\epsilon\|_{L^2(\Gamma_{\mathrm{obs}}\times(0,\,T))}^2 =\int_0^T\|e_\epsilon(t)\|_{L^2(\Gamma_{\mathrm{obs}})}^2\,dt \leq C_N\int_0^T\|e_\epsilon(t)\|_{H^1(N)}^2\,dt \leq C\mathrm{ess\,sup}_{0< t < T} \|e_\epsilon(t)\|_{H^1(\mathcal{R}^R_\epsilon)}^2 \leq C\epsilon^5,
\end{equation*}
where $C>0$ is independent of $\epsilon$. The proof of \eqref{eq:small-obstacle-observation} is complete.
\end{proof}

Moreover, we introduce the following integral identity for later use.
\begin{lemma}
\label{lem:spherical second moment}
For $1\leq i,\,j \leq 3$, it holds that
\begin{equation*}
    \int_{\mathbb{S}^2} \boldsymbol{z}_i \boldsymbol{z}_j ds(\boldsymbol{z}) =\frac{4\pi}{3} \delta_{ij},
\end{equation*}
where $\delta_{ij}$ denotes the Kronecker delta. Consequently, for any $\boldsymbol{a},\, \boldsymbol{b} \in \mathbb{R}^3$, we have
\begin{equation}
    \int_{\mathbb{S}^2} (\boldsymbol{a} \cdot \boldsymbol{z}) (\boldsymbol{b} \cdot \boldsymbol{z}) ds(\boldsymbol{z}) =\frac{4\pi}{3} \boldsymbol{a} \cdot \boldsymbol{b}.
\end{equation}
\end{lemma}

We are now in a position to establish the main theoretical result of this paper, which provides an explicit representation of the topological derivative of \eqref{eq:J1}.
\begin{theorem}
\label{the:topological derivative}
Under Assumption~\ref{ass:assumption}, consider the following adjoint problem:
\begin{equation}
\left\{
\begin{aligned}
& \partial_t^2 \hat{u} - c^{2}\Delta \hat{u}= (u-u_{\mathrm{obs}}) \delta_{\Gamma_{\mathrm{obs}}} &\quad  & \mathrm{in}\  
(\mathbb{R}^3 \setminus \overline{\Omega}) \times(0,\,T), \\
& \partial_{\boldsymbol{\nu}} \hat{u} = 0  &\quad  & \mathrm{on} \  \partial\Omega  \times(0,\,T),  \\
& \hat{u}(\boldsymbol{x},\,T)= \partial_t \hat{u}(\boldsymbol{x},\,T)=0  &\quad  & \mathrm{in}\  \mathbb{R}^3 \setminus \overline{\Omega},
\end{aligned}
\right.
\label{eq:adjoint_wave equation1}
\end{equation}
where $\delta_{\Gamma_{\mathrm{obs}}}$ denotes the Dirac distribution supported on $\Gamma_{\mathrm{obs}}$. Then, for
$\mathcal{R}=\mathbb{R}^3 \setminus \overline{\Omega}$, the following asymptotic expansion holds as $\epsilon \to 0^+$:
\begin{equation}
J(\mathcal{R}_\epsilon) = J(\mathcal{R}) + |B_\epsilon| \mathscr{T}(\boldsymbol{x},\,\mathcal{R}) + o(|B_\epsilon|),
\label{eq: J difference}
\end{equation}
where $|B_\epsilon|=\frac{4\pi}{3}\epsilon^3$ and the topological derivative is given by
\begin{equation}
\mathscr{T}(\boldsymbol{x},\,\mathcal{R})= c^2 \int_0^T \Big[ \frac{3}{2} \nabla u(\boldsymbol{x},\,t) \cdot \nabla \hat{u}(\boldsymbol{x},\,t) + \Delta u(\boldsymbol{x},\,t)  \hat{u}(\boldsymbol{x},\,t) \Big] dt, \quad \boldsymbol{x}\in \mathcal{R}.
\label{eq:expression of topological derivative}
\end{equation}
\end{theorem}

\begin{proof}
By the definition of the functional \eqref{eq:J1}, we have
\begin{equation}
    J(\mathcal{R}_\epsilon)- J(\mathcal{R}) = I_\epsilon + \frac{1}{2} \|w_\epsilon\|^2_{L^2(\Gamma_{\mathrm{obs}} \times(0,\,T))},
    \label{eq:JJIW}
\end{equation}
where 
\begin{equation}
    I_\epsilon := \int_0^T \int_{\Gamma_{\mathrm{obs}}} w_\epsilon(u-u_{\mathrm{obs}}) ds(\boldsymbol{y})dt.
    \label{eq:I epsilon}
\end{equation}
By Lemma~\ref{lem:small-neumann-obstacle}, the quadratic remainder satisfies
\begin{equation*}
\frac{1}{2} \|w_\epsilon\|_{L^2(\Gamma_{\mathrm{obs}} \times(0,\,T))}^2 = O(\epsilon^5).
\end{equation*}
Therefore, it remains to determine the leading-order asymptotics of $I_\epsilon$.

For sufficiently small $\epsilon$, integration by parts in time together with Green's second identity in space yields
\begin{equation}
\int_0^T \int_{\mathcal{R}^R_\epsilon} (w_\epsilon \mathcal{L}\hat{u} -\hat{u} \mathcal{L} w_\epsilon) d\boldsymbol{y} =  \int_{\mathcal{R}^R_\epsilon} \big[ w_\epsilon \partial_t \hat{u} - \hat{u} \partial_t w_\epsilon \big]_{t=0}^{T} d\boldsymbol{y} + c^2 \int_0^T \int_{\partial \mathcal{R}^R_\epsilon} (\hat{u}\partial_\nu w_\epsilon - w_\epsilon \partial_\nu \hat{u} ) ds(\boldsymbol{y})dt. 
\label{eq:wu integral}
\end{equation}
By \eqref{eq:perturbed scattered wave} and \eqref{eq:adjoint_wave equation1}, the fields $w_\epsilon$ and $\hat{u}$ satisfy
\begin{equation}
\mathcal{L} w_\epsilon =0, \quad \mathcal{L} \hat{u}= (u-u_{\mathrm{obs}}) \delta_{\Gamma_{\mathrm{obs}}} \quad \mathrm{in} \ \mathcal{R}_\epsilon.
\label{eq:equ of Ls}
\end{equation}
Combining \eqref{eq:I epsilon}, \eqref{eq:wu integral} and \eqref{eq:equ of Ls}, we obtain
\begin{equation*}
I_\epsilon = c^2 \int_0^T \int_{\partial B_\epsilon(\boldsymbol{x})} (\hat{u}\partial_\nu w_\epsilon - w_\epsilon \partial_\nu \hat{u} ) ds(\boldsymbol{y})dt
= c^2 \int_0^T \int_{\partial B_\epsilon(\boldsymbol{x})} (\hat{u}\partial_\rho u + w_\epsilon \partial_\rho \hat{u} ) ds(\boldsymbol{y})dt,
\end{equation*}
where $\partial_\rho =-\partial_{\boldsymbol{\nu}}$ denotes differentiation in the outward radial direction from the center $\boldsymbol{x}$ of $B_\epsilon(\boldsymbol{x})$.

We now evaluate the two boundary contributions separately. By the divergence theorem, we have
\begin{equation}
\int_{\partial B_\epsilon(\boldsymbol{x})} \hat{u}\partial_\rho u \, ds(\boldsymbol{y}) = \int_{ B_\epsilon(\boldsymbol{x})} (\nabla \hat{u} \cdot \nabla u + \hat{u} \Delta u) d\boldsymbol{y}= |B_\epsilon| (\nabla \hat{u} \cdot \nabla u + \hat{u} \Delta u) (\boldsymbol{x},\,t) + o(\epsilon^3)
\label{eq:I_epsilon part 1}
\end{equation}
uniformly for $t \in(0,\,T)$. 

To evaluate the second contribution, introduce the change of variables $\boldsymbol{y}=\boldsymbol{x}+\epsilon \boldsymbol{z}, \ \boldsymbol{z}\in \mathbb{S}^2$. Then, we get $d s(\boldsymbol{y}) = \epsilon^2 ds(\boldsymbol{z})$ and $\partial_\rho \hat{u}(\boldsymbol{x} +\epsilon \boldsymbol{z},\,t) = \nabla \hat{u}(\boldsymbol{x},\,t) \cdot \boldsymbol{z} + O(\epsilon)$ uniformly for
$(\boldsymbol{z},\,t) \in \mathbb{S}^2 \times (0,\,T)$. Furthermore, Lemma~\ref{lem:small-neumann-obstacle} gives
\begin{equation*}
w_\epsilon(\boldsymbol{x}+\epsilon\boldsymbol{z},\,t) = \frac{\epsilon}{2} \nabla u(\boldsymbol{x},\,t) \cdot \boldsymbol{z}
+ r_\epsilon(\boldsymbol{z},\,t),
\end{equation*}
where $\|r_\epsilon\|_{L^2(\mathbb{S}^2\times(0,\,T))} =O(\epsilon^2)$. Consequently, we obtain
\begin{equation*}
\int_0^T \int_{\partial B_\epsilon} w_\epsilon \partial_\rho \hat{u} \, ds(\boldsymbol{y})dt = \frac{\epsilon^3}{2} \int_0^T\int_{\mathbb S^2}
\big(\nabla u(\boldsymbol{x},\,t) \cdot \boldsymbol{z} \big) \big(\nabla \hat{u}(\boldsymbol{x},\,t) \cdot \boldsymbol{z} \big) \, ds(\boldsymbol{z})dt 
+o(\epsilon^3).
\end{equation*}
Applying Lemma~\ref{lem:spherical second moment}, we deduce that
\begin{equation}
\int_0^T \int_{\partial B_\epsilon} w_\epsilon \partial_\rho \hat{u} \, ds(\boldsymbol{y})dt = \frac{|B_\epsilon|}{2} \int_0^T\nabla u(\boldsymbol{x},\,t)\cdot\nabla \hat{u}(\boldsymbol{x},\,t) dt +o(\epsilon^3).
\label{eq:I_epsilon part 2}
\end{equation}

Combining \eqref{eq:I_epsilon part 1} and \eqref{eq:I_epsilon part 2} yields
\begin{equation}
    I_\epsilon = c^2 |B_\epsilon| \int_0^T \Big[ \frac{3}{2} \nabla u \cdot \nabla \hat{u} + \Delta u(\boldsymbol{x},\,t)  \hat{u}(\boldsymbol{x},\,t) \Big] dt + o(\epsilon^3).
    \label{eq:I_epsilon with error}
\end{equation}
Finally, substituting \eqref{eq:I_epsilon with error} into \eqref{eq:JJIW}, we obtain the asymptotic expansion \eqref{eq: J difference} and the explicit representation of the
topological derivative given by \eqref{eq:expression of topological derivative}. This completes the proof.
\end{proof}

\begin{remark}
\label{rem:ui for wave equation}
Suppose that the incident field $u^i$ satisfies the wave equation in a sufficiently large domain $B_R$. Then the total field satisfies
\begin{equation*}
\partial_t^2 u- c^2 \Delta u =0, \quad (\boldsymbol{x},\,t) \in (B_R\setminus\overline\Omega) \times(0,\,T),
\end{equation*}
and the topological derivative \eqref{eq:expression of topological derivative} reduces to
\begin{equation*}
\mathscr{T}(\boldsymbol{x},\, \mathcal{R})  =  \int_0^T \Big[ \frac{3}{2}c^2 \nabla u \cdot \nabla \hat{u} -   \partial_t u  \partial_t \hat{u}  \Big] dt, \quad \boldsymbol{x}\in \mathcal{R}.
\end{equation*}
Thus, the topological derivative can be expressed entirely in terms of the first-order spatial and temporal derivatives of the total and adjoint fields.
\end{remark}

\begin{remark}
\label{rem:noise effect}
It follows from \eqref{eq:expression of topological derivative} that the ill-posedness in computing the topological derivative is primarily driven by the first-order derivatives of the adjoint field $\hat{u}$, since $\hat{u}$ depends on the noisy measurement data $u_{\mathrm{obs}}$. 
\end{remark}

\section{Reconstruction schemes in practical applications}
\label{sec:Reconstruction schemes}
In this section, we propose reconstruction schemes adapted to practical observation settings, with particular emphasis on scattering generated by incident plane and spherical waves. Although the incident fields considered in these schemes may not satisfy the temporal regularity assumptions imposed in Assumption~\ref{ass:assumption}, the proposed method can still be implemented numerically.

Incident plane waves are modeled by
\begin{equation}
u^i(\boldsymbol{x},\,t)= \mathcal{U} \sin \Big( \omega \big( t- \frac{\boldsymbol{x}\cdot \boldsymbol{d}+l}{c} \big) \Big) H \Big(t- \frac{\boldsymbol{x}\cdot \boldsymbol{d}+l}{c} \Big), \quad |\boldsymbol{d}|=1,
\label{eq:plane incident waves}
\end{equation}
where $\boldsymbol{d}$ denotes the direction of propagation and $l$ is a constant. Here, $H$ denotes the Heaviside function, while $|\mathcal{U}|$ and $\omega$ denote the amplitude and angular frequency, respectively. Typically, $l$ is chosen sufficiently large such that
$u^i(\boldsymbol{x},\,t)\equiv 0$ for $\boldsymbol{x}\in\overline{\Omega}$ when $t\leq 0$.
Incident spherical waves are modeled by
\begin{equation}
u^i(\boldsymbol{x},\,t)= \frac{\mathcal{G}(t-|\boldsymbol{x}-\boldsymbol{y}|/c)}{|\boldsymbol{x}-\boldsymbol{y}|}  H \Big( t-\frac{|\boldsymbol{x}-\boldsymbol{y}|-l}{c} \Big), 
\label{eq:spherical incident waves}
\end{equation}
where $\boldsymbol{y}$ denotes the location of the point source and $\mathcal{G}$ is a twice continuously differentiable function. For further details on these incident fields, we refer to \cite[Chapter~4.3]{Martin2021}.

Let $\Omega_0$ denote the true, unknown scatterer, to distinguish it from the obstacle configuration $\Omega$ employed in the computational reference model. A key step in the numerical evaluation of the topological derivative \eqref{eq:expression of topological derivative} is computing the adjoint field $\hat{u}$, i.e., the solution to \eqref{eq:adjoint_wave equation1}, which depends on the measurement data. In practice, the wave field is not recorded on the entire observation surface $\Gamma_{\mathrm{obs}}$, but rather at a finite set of receivers $\{ \boldsymbol{x}_1,\,\ldots,\,\boldsymbol{x}_M \}$, with $M\in \mathbb{N}^+$. 

\textbf{First, we consider the practically relevant case in which no prior information about the scatterer is available, i.e., $\Omega=\emptyset$ in \eqref{eq:J1}.}

In this case, the total field associated with the computational model reduces to the incident field, i.e., $u=u^i$, while the field scattered by $\Omega_0$ at the receiver locations can be approximated by $u_{\mathrm{obs}}-u$. Accordingly, the adjoint
problem \eqref{eq:adjoint_wave equation1} becomes
\begin{equation}
    \left\{
\begin{aligned}
& \hat{u}_{tt} - c^{2}\Delta \hat{u}= \sum_{k=1}^M \big( u(\boldsymbol{x}_k,\,t)-u_{\mathrm{obs}}(\boldsymbol{x}_k,\,t) \big) \delta(\boldsymbol{x}- \boldsymbol{x}_k) &\quad   & \mathrm{in}\ \mathbb{R}^3 \times(0,\,T), \\
& \hat{u}(\boldsymbol{x},\,T)= \partial_t \hat{u}(\boldsymbol{x},\,T)=0  &\quad  & \mathrm{in}\  \mathbb{R}^3.
\end{aligned}
\right.
\label{eq:adjoint_wave equation2}
\end{equation}

We decompose the adjoint field as $\hat{u}=\hat{u}_1+\hat{u}_2$, where $\hat{u}_1$ is a particular solution of the inhomogeneous wave equation and $\hat{u}_2$ is a solution of the homogeneous wave equation chosen so that the terminal conditions in \eqref{eq:adjoint_wave equation2} are satisfied. More precisely, a particular solution $\hat{u}_1$ may be represented in the outgoing form
\begin{equation}
\hat{u}_1(\boldsymbol{x},\,t)= \sum_{k=1}^M \frac{(u-u_{\mathrm{obs}})(\boldsymbol{x}_k,\, t-c^{-1}|\boldsymbol{x}-\boldsymbol{x}_k|)}{4\pi c^2 |\boldsymbol{x}-\boldsymbol{x}_k|},
\label{eq:u_hat outward}
\end{equation}
or, alternatively, in the incoming form
\begin{equation}
\hat{u}_1(\boldsymbol{x},\,t)= \sum_{k=1}^M \frac{(u-u_{\mathrm{obs}})(\boldsymbol{x}_k,\, t+c^{-1}|\boldsymbol{x}-\boldsymbol{x}_k|)}{4\pi c^2 |\boldsymbol{x}-\boldsymbol{x}_k|}.
\label{eq:u_hat inward}
\end{equation}
While $\hat{u}_2$ satisfies
\begin{equation*}
    \left\{
\begin{aligned}
& \partial_t^2\hat{u}_2 - c^{2}\Delta \hat{u}_2= 0 & \quad   & \mathrm{in}\ \mathbb{R}^3\times(0,\,T), \\
& \hat{u}_2(\boldsymbol{x},\,T)= -\hat{u}_1(\boldsymbol{x},\,T) & \quad  & \mathrm{in}\  \mathbb{R}^3, \\
& \partial_t \hat{u}_2(\boldsymbol{x},\,T)=-\partial_t \hat{u}_1(\boldsymbol{x},\,T)  & \quad  & \mathrm{in}\  \mathbb{R}^3.
\end{aligned}
\right.
\end{equation*}
In both representations, the sampling point $\boldsymbol{x}$ is assumed not to coincide with any receiver location, as is typically the case in practical measurement configurations. To ensure that \eqref{eq:u_hat inward} is well defined for time arguments exceeding $T$ and is compatible with the terminal conditions, we extend the data beyond the observation interval by setting
\begin{equation*}
u_{\mathrm{obs}}(\boldsymbol{x}_k,t)
=
u(\boldsymbol{x}_k,t),
\quad
t\geq T,\quad k=1,\ldots,M.
\end{equation*}

The representations \eqref{eq:u_hat outward} and \eqref{eq:u_hat inward} correspond to outward- and inward-propagating wave fields, respectively. In typical measurement configurations, the distance between the receivers and the true obstacle $\Omega_0$ is much larger than the characteristic size of the scatterer, namely,
\begin{equation*}
c^{-1} \mathrm{diam}(\Omega_0) \ll \inf \{ |\boldsymbol{x}- \boldsymbol{x}_k| \ | \, \boldsymbol{x}\in \Omega_0 \}, \quad k=1,\,\ldots,\,M,
\end{equation*}
where $\mathrm{diam}(\Omega_0):=\sup \{ |\boldsymbol{x}-\boldsymbol{y}|: \boldsymbol{x},\,\boldsymbol{y}\in \Omega_0 \}$ denotes the diameter of $\Omega_0$. In this regime, $\Omega_0$ can be regarded as a \lq\lq small\rq\rq \ scatterer for fixed $T$; see \cite{Martin2022} for this criterion. The following qualitative arguments suggest that the adjoint field propagates inward.

Suppose the incident wave is causal and sufficiently smooth. By the finite propagation speed of waves, one has $(u_{\mathrm{obs}}-u)(\boldsymbol{x}_k,\,t) \approx 0$ for $t<c^{-1}|\boldsymbol{x}_k-\boldsymbol{x}|$ and $\boldsymbol{x} \in \Omega_0$. If the outward-propagating representation \eqref{eq:u_hat outward} was used, then \eqref{eq:expression of topological derivative} would imply
\begin{equation*}
\mathscr{T}(\boldsymbol{x},\,\Omega)\approx 0,
\quad
\boldsymbol{x}\in\Omega_0,
\end{equation*}
whenever the final time satisfies
\begin{equation*}
T\leq \inf \{ 2c^{-1} |\boldsymbol{x}- \boldsymbol{x}_k|\, | \, \boldsymbol{x}\in \Omega_0,\,k=1,\,\ldots,\,M \}.
\end{equation*}
However, the topological derivative is expected to attain large negative values inside the true scatterer. This inconsistency suggests that the outward-propagating representation \eqref{eq:u_hat outward} is not appropriate.

In contrast, when the inward-propagating representation \eqref{eq:u_hat inward} is used, the adjoint field $\hat{u}_1$ and the total field $u$ have nearly the same phase at points $\boldsymbol{x}\in\Omega_0$. For an incident plane wave, the corresponding phase variation over $\Omega_0$ is of order
\begin{equation*}
\omega c^{-1}\mathrm{diam}(\Omega_0).
\end{equation*}
Consequently, substituting \eqref{eq:u_hat inward} into \eqref{eq:expression of topological derivative} predicts large negative values of the topological derivative for $\boldsymbol{x}\in\Omega_0$, in agreement with the expected behavior.

\textbf{Second, we address the situation in which partial prior information about the object is available, i.e. $\Omega\neq \emptyset$ in \eqref{eq:J1}.}

Then the adjoint problem \eqref{eq:adjoint_wave equation1} becomes
\begin{equation}
    \left\{
\begin{aligned}
& \hat{u}_{tt} - c^{2}\Delta \hat{u}= \sum_{k=1}^M \big( u(\boldsymbol{x}_k,\,t)-u_{\mathrm{obs}}(\boldsymbol{x}_k,\,t) \big) \delta(\boldsymbol{x} -\boldsymbol{x}_k) &\quad   & \mathrm{in}\ (\mathbb{R}^3\setminus \overline{\Omega}) \times(0,\,T), \\
& \partial_{\boldsymbol{\nu}} \hat{u} = 0  &\quad  & \mathrm{on} \ \partial \Omega \times(0,\,T),  \\
& \hat{u}(\boldsymbol{x},\,T)= \partial_t \hat{u}(\boldsymbol{x},\,T)=0  &\quad  & \mathrm{in}\  \mathbb{R}^3\setminus \overline{\Omega},
\end{aligned}
\right.
\label{eq:adjoint_wave equation3}
\end{equation}
where $u$ and $u_{\mathrm{obs}}$ represent the total fields corresponding to the reference domain $\Omega$ and the true scatterer $\Omega_0$, respectively; hence $u_{\mathrm{obs}}-u$ represents their discrepancy at the receiver locations. To solve \eqref{eq:adjoint_wave equation3} numerically, we decompose the adjoint field as $\hat{u}=\hat{u}_1+\hat{u}_2$, where $\hat{u}_1$ is given by the inward-propagating representation \eqref{eq:u_hat inward}, and $\hat{u}_2$ solves the following exterior terminal-boundary value problem:
\begin{equation}
    \left\{
\begin{aligned}
& \partial_t^2\hat{u}_2 - c^{2}\Delta \hat{u}_2= 0 & \quad   & \mathrm{in}\ (\mathbb{R}^3\setminus \overline{\Omega})\times(0,\,T), \\
& \partial_{\boldsymbol{\nu}} \hat{u}_2 = -\partial_{\boldsymbol{\nu}} \hat{u}_1  &\quad  & \mathrm{on} \ \partial \Omega \times(0,\,T),  \\
& \hat{u}_2(\boldsymbol{x},\,T)= -\hat{u}_1(\boldsymbol{x},\,T) & \quad  & \mathrm{in}\  \mathbb{R}^3\setminus \overline{\Omega}, \\
& \partial_t \hat{u}_2(\boldsymbol{x},\,T)=-\partial_t \hat{u}_1(\boldsymbol{x},\,T)  & \quad  & \mathrm{in}\  \mathbb{R}^3\setminus \overline{\Omega}.
\end{aligned}
\right.
\label{eq:uhat_2}
\end{equation}

Finally, to characterize the reconstruction obtained by the topological derivative method within the admissible search domain $\mathcal{D}^{\mathrm{hyp}}$, we define
\begin{equation}
\tilde{\Omega} :=\big\{ \boldsymbol{x} \in \mathcal{D}^{\mathrm{hyp}} | \mathscr{T}(\boldsymbol{x},\,\Omega) < m + \tilde{C}(M-m) \big\}, \quad 
m=\inf\limits_{\boldsymbol{y}\in\mathcal{D}^{\mathrm{hyp}}} \{ \mathscr{T}(\boldsymbol{y},\,\Omega) \}, \quad 
M=\sup \limits_{\boldsymbol{y}\in\mathcal{D}^{\mathrm{hyp}}} \{ \mathscr{T}(\boldsymbol{y},\,\Omega) \}. 
\label{eq:approx of shape}
\end{equation}
Here, $0<\tilde{C}<1$ is a user-specified threshold parameter. It immediately follows from the definition that $\tilde{\Omega}$ expands monotonically as $\tilde{C}$ increases.

\section{Numerical experiments}
\label{sec:Numerical experiment}
In this section, we demonstrate the efficiency and accuracy of our method through numerical experiments. For the numerical solution of the direct scattering problem \eqref{eq:wave equation}, we adopt the methods proposed in \cite{H-W2024,H-L-W2025}. 

First, we validate the effectiveness of the topological derivative method for single-obstacle scattering under plane wave and spherical wave illuminations, without assuming any prior geometric information about the scatterer. In these experiments, the propagation directions of the incident plane waves and the source locations of the spherical waves are chosen to provide approximately uniform angular coverage over the unit sphere. We then examine the performance of the proposed method under limited-aperture illuminations, where the incident waves are restricted to a prescribed subset of directions. 

Next, we consider configurations involving multiple sound-hard obstacles and investigate the influence of multiple scattering on the reconstruction results. Particular attention is paid to the local extrema of the topological derivative, which may reflect interference and multiple-scattering effects arising from acoustic interactions among the obstacles. 

Finally, we investigate the incorporation of partial prior geometric information into the reconstruction procedure. Two scenarios are considered: (i) partial knowledge of a subregion contained in a single obstacle; and (ii) prior knowledge of the locations and shapes of a subset of obstacles in a multiple-scattering configuration.

\subsection{Reconstructions without prior information}

We begin by reconstructing the location and shape of a single obstacle. The incident field is taken as a coherent superposition of plane waves propagating in multiple directions, all with the same angular frequency.

\begin{example}
\label{exa:topo of single obstacle for the plane wave}
Consider the incident plane wave
\begin{equation}
u^i(\boldsymbol{x},\,t) := -\sum_{\boldsymbol{d}\in \mathrm{Fib}(N_{\mathrm{inc}})} \sin \Big( \omega \big( t- \frac{\boldsymbol{x}\cdot \boldsymbol{d}+l}{c} \big) \Big) H \big(t- \frac{\boldsymbol{x}\cdot \boldsymbol{d}+l}{c} \big), \quad (\boldsymbol{x},\,t) \in \mathbb{R}^3 \times (0,\,+\infty),
\label{eq:plane wave sin_x}
\end{equation}
where $N_{\mathrm{inc}} \in \mathbb{N}^+$, and $\mathrm{Fib}(N_{\mathrm{inc}})$ denotes the Fibonacci point set \cite{K-I-S-S2015}, which is used to approximate a uniform distribution of points on the unit sphere. Specifically, the Fibonacci point set is defined as
\begin{equation*}
    \mathrm{Fib}(n):=\{ \boldsymbol{d}_i |\, i=0,\,\ldots,\,n-1 \}, \quad n \in \mathbb{N}^+,
\label{eq:Fibonacci Point Sets}
\end{equation*}
where
\begin{equation*}
\begin{aligned}
\boldsymbol{d}_i=& \big( \cos(\theta_i)\sin(\phi_i),\, \sin(\theta_i)\sin(\phi_i),\, \cos(\phi_i) \big), \\
\theta_i= & \frac{2\pi i}{\mathrm{Gr}}, \quad \mathrm{Gr}=  \frac{1+\sqrt{5}}{2}, \quad \phi_i=\arccos \Big( 1-\frac{2i+1}{n} \Big).
\end{aligned}
\end{equation*}
The receiver locations on the observation surface $\Gamma_{\mathrm{obs}}$ are chosen as
\begin{equation}
    I_1 :=\{\boldsymbol{x}= R_{\mathrm{obs}}  \boldsymbol{d}\ |\, \boldsymbol{d}\in \mathrm{Fib}(M) \}, \quad R_{\mathrm{obs}} \in \mathbb{R}^+, \quad M  \in \mathbb{N}^+.
\label{eq: I_1 for all directions}
\end{equation}
Using the measured data $u_\mathrm{obs}(\boldsymbol{x},\,t)$ for $\boldsymbol{x} \in I_1$ and $t\in(0,\,T)$, we reconstruct two types of obstacles: ellipsoid and bean-shaped obstacles. Their boundaries are parameterized by
\begin{eqnarray}
&&\mathrm{\bf Ellipsoid:} \quad z(\theta,\phi)=\gamma \left(
\begin{array}{ccc}
1.2 &0 &0 \\
0 &1 &0 \\
0 &0 & 0.8
\end{array}
\right) \mathrm{sph}(\theta,\phi) + \boldsymbol{x}_{\mathrm{ell}}, \nonumber \\
&&\mathrm{\bf Bean:} \quad z(\theta,\phi)=\gamma \left(
\begin{aligned}
& 0.8\sqrt{1-0.1\cos{(\pi \cos{\theta})}} \sin{\theta}\cos{\phi} \\
& 0.8\sqrt{1-0.4\cos{(\pi \cos{\theta})}} \sin{\theta}\sin{\phi}+0.3\cos{(\pi \cos{\theta})} \\
& \cos{\theta}
\end{aligned}
\right) + \boldsymbol{x}_{\mathrm{bean}}, \nonumber \\
&& \mathrm{sph}(\theta,\,\phi):=(\sin \theta \cos \phi,\, \sin \theta \sin \phi,\, \cos \theta )^\top,\ \ \theta\in[0,\,\pi],\ \ \phi\in[0,\,2\pi]. \nonumber \\
&& \boldsymbol{x}_{\mathrm{ell}}=\boldsymbol{x}_{\mathrm{bean}}=(0,\,0,\,-0.8)^\top. \nonumber
\end{eqnarray}
\end{example}

\begin{figure}[htbp] 
 \centering

 \subfloat[$\omega=0.5$]
 {
    \includegraphics[width=0.96\textwidth]{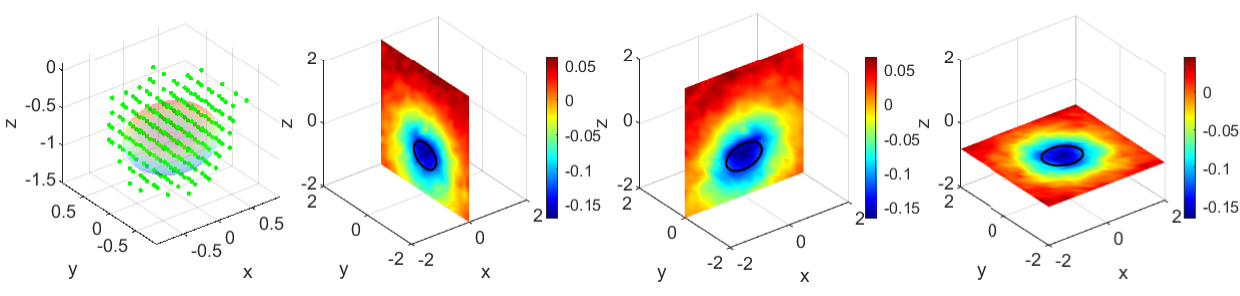}
  }
  \vspace{0.5em}

  \subfloat[$\omega=1$]
  {
	\includegraphics[width=0.96\textwidth]{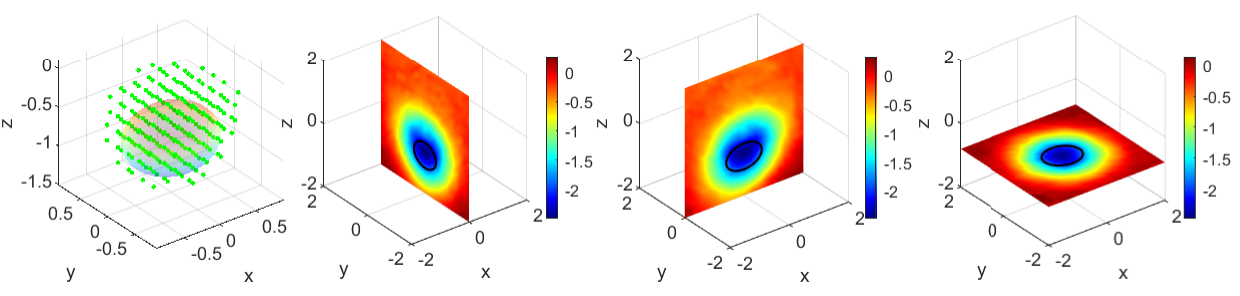}
  }
  \vspace{0.5em}
  
  \subfloat[$\omega=2$]
  {
	\includegraphics[width=0.96\textwidth]{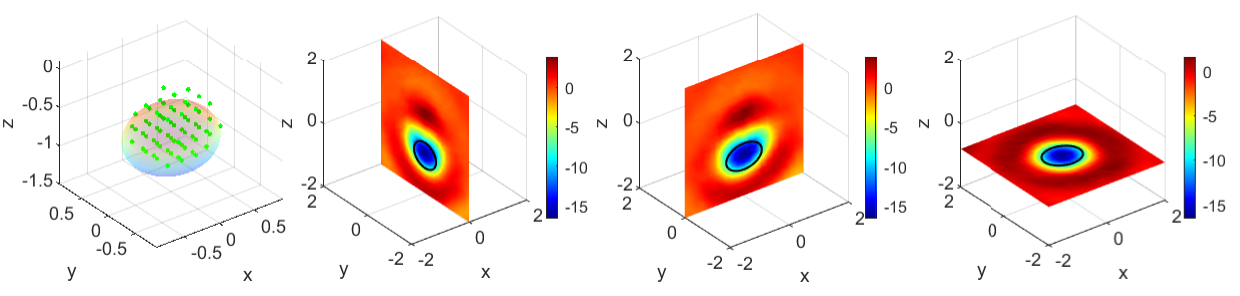}
  }
  \vspace{0.5em}
  
  \subfloat[$\omega=3$]
  {
	\includegraphics[width=0.96\textwidth]{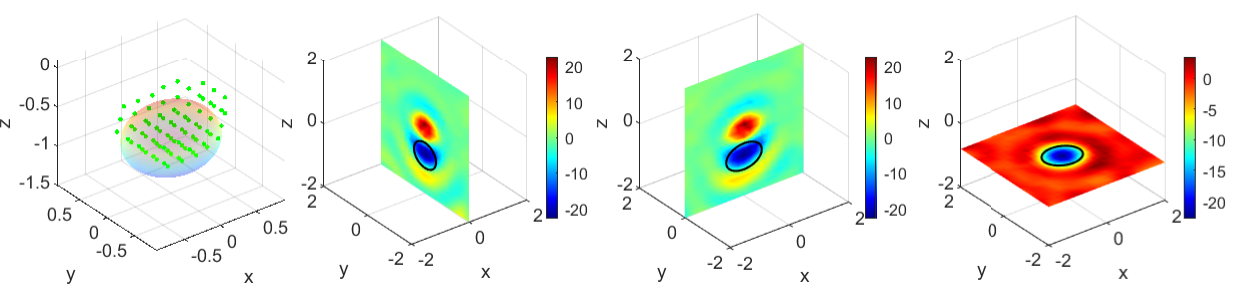}
  }
  \caption{Reconstructions of an ellipsoidal obstacle under plane wave illuminations with different frequency $\omega$ (Example~\ref{exa:topo of single obstacle for the plane wave}). A total of $8000$ grid points are sampled uniformly in $\mathcal{D}^{\mathrm{hyp}}=(-2,\,2) \times (-2,\,2) \times (-2,\,2)$. In each subfigure, the green points in the left panel represent the reconstruction $\tilde{\Omega}$ obtained with $\tilde{C}=0.3$; the three panels on the right display the topological derivatives on the slices $\{x=0\}$, $\{y=0\}$, and $\{z=-0.8\}$, respectively, each plotted using $400$ grid points. The black solid curve indicates the obstacle boundary on the corresponding slice.}
 \label{fig:topo_der ell_pw}
\end{figure}

\begin{figure}[htbp] 
 \centering
 
  \subfloat[$\omega=0.5$]
  {
	\includegraphics[width=0.96\textwidth]{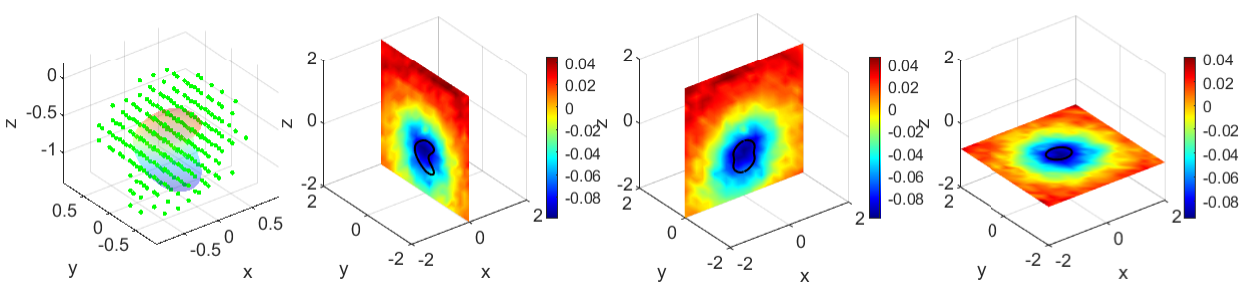}
  }
  \vspace{0.5em}

  \subfloat[$\omega=1$]
  {
	\includegraphics[width=0.96\textwidth]{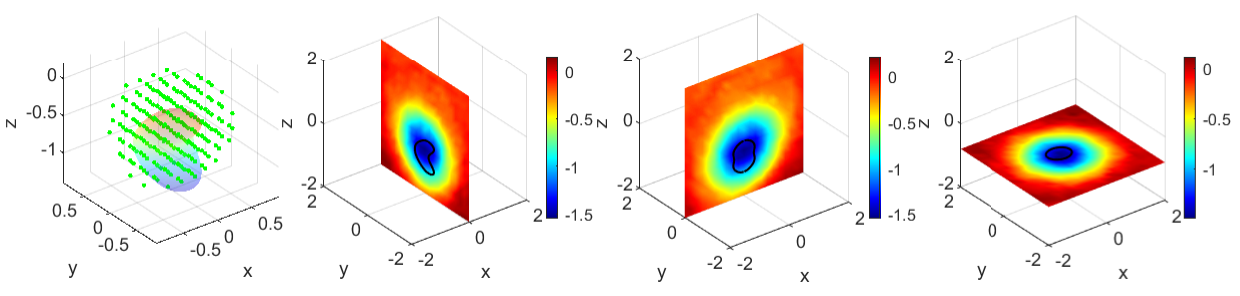}
  }
  \vspace{0.5em}
  
  \subfloat[$\omega=2$]
  {
	\includegraphics[width=0.96\textwidth]{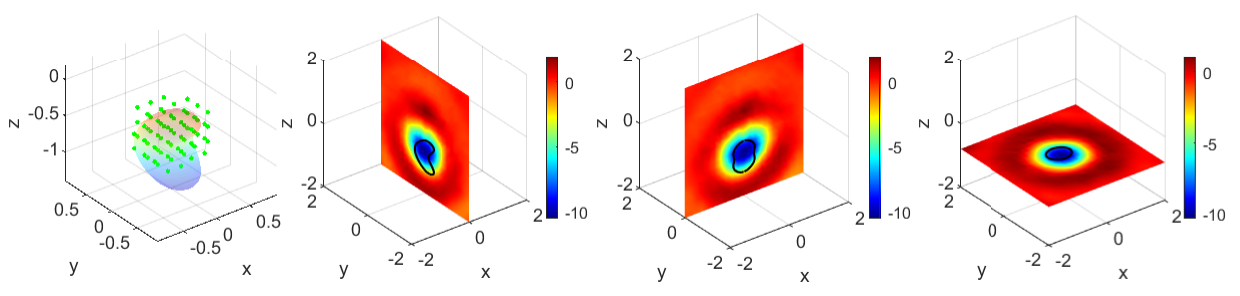}
  }
  \vspace{0.5em}
  
  \subfloat[$\omega=3$]
  {
	\includegraphics[width=0.96\textwidth]{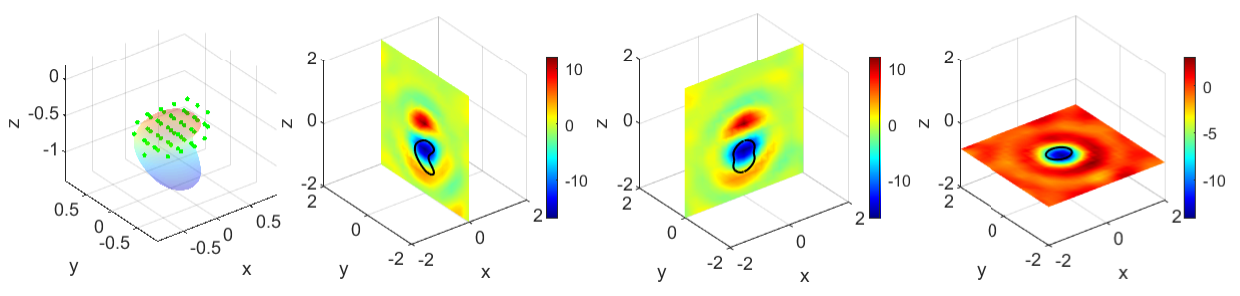}
  }
  \caption{Reconstructions of a bean-shaped obstacle under plane wave illuminations with different frequency $\omega$ (Example~\ref{exa:topo of single obstacle for the plane wave}). A total of $8000$ grid points are sampled uniformly in $\mathcal{D}^{\mathrm{hyp}}=(-2,\,2) \times (-2,\,2) \times (-2,\,2)$. In each subfigure, the green points in the left panel represent the reconstruction $\tilde{\Omega}$ obtained with $\tilde{C}=0.3$; the three panels on the right display the topological derivatives on the slices $\{x=0\}$, $\{y=0\}$, and $\{z=-0.8\}$, respectively, each plotted using $400$ grid points. The black solid curve indicates the obstacle boundary on the corresponding slice.}
 \label{fig:topo_der bean_pw}
\end{figure}

We choose the parameters $l=1.4,\, N_{\mathrm{inc}}=20,\, M=30,\, R_{\mathrm{obs}}=4,\, \gamma=0.5$, and $T=8$. For incident plane waves with angular frequencies $\omega=0.5,\,1,\,2$, and $3$, Figures \ref{fig:topo_der ell_pw} and \ref{fig:topo_der bean_pw} show the reconstruction results obtained by the topological derivative method for an ellipsoidal and a bean-shaped obstacle, respectively. Under the same settings, the method yields more accurate reconstructions for the ellipsoidal obstacle than for the bean-shaped obstacle, because the latter is nonconvex and geometrically more complex. For a fixed obstacle, increasing the angular frequency tends to shrink the reconstructed region (green grid points in the left panel) when the same truncation parameter $\tilde{C}=0.3$ is used. This behavior is expected, since higher frequencies provide stronger spatial resolution and are therefore more effective for localizing the obstacle. On the slices $\{x=0\}$, $\{y=0\}$, and $\{z=-0.8\}$, the blue regions indicate the locations where the topological derivative attains large negative values, suggesting the presence and approximate shape of the obstacle. Except for the lower-frequency cases $\omega=0.5$ and $1$, the reconstructions exhibit a slight shift toward the center (the origin in the simulations), indicating sensitivity to the symmetry of the incident fields and the receiver configuration.

Next, we present the reconstruction results for spherical wave illuminations, where the incident field is taken as a coherent superposition of spherical waves emitted by multiple point sources with the same angular frequency.

\begin{example}
\label{exa:topo of single obstacle for the spherical wave}
Consider the incident spherical wave
\begin{equation*}
\begin{aligned}
u^i(\boldsymbol{x},\,t) & := -10 \sum_{\boldsymbol{d}\in \mathrm{Fib}(N_{\mathrm{inc}})}\frac{\sin \big( \omega \big( t- \frac{|\boldsymbol{x}- R_{\mathrm{source}}\boldsymbol{d} |-l}{c} \big) \big)}{|\boldsymbol{x}- R_{\mathrm{source}}\boldsymbol{d} |}   \\
& \qquad\qquad\qquad\qquad \times H \big(t- \frac{|\boldsymbol{x}-R_{\mathrm{source}}\boldsymbol{d}|-l}{c} \big), \quad (\boldsymbol{x},\,t) \in \mathbb{R}^3 \times (0,\,+\infty),
\end{aligned}
\end{equation*}
where $N_{\mathrm{inc}} \in \mathbb{N}^+$, and $R_{\mathrm{source}} \in \mathbb{R}^+$  is the radius of the sphere on which the point sources are located. The set $I_1$ of receiver locations on the observation surface $\Gamma_{\mathrm{obs}}$ is chosen as in \eqref{eq: I_1 for all directions}. Using the measured data $u_\mathrm{obs}(\boldsymbol{x},\,t)$ for $x\in I_1$ and $t\in(0,\,T)$, we reconstruct an ellipsoidal obstacle parameterized by
\begin{equation*}
\mathrm{\bf Ellipsoid:} \quad z(\theta,\phi)= \left(
\begin{array}{ccc}
0.6 &0 &0 \\
0 & 0.5 &0 \\
0 &0 & 0.4
\end{array}
\right) \mathrm{sph}(\theta,\phi) + (0,\,0,\,-0.8)^\top, \quad \theta\in[0,\,\pi], \ \phi\in[0,\,2\pi].
\end{equation*}
\end{example}

\begin{figure}[htbp] 
 \centering
 
  \subfloat[$\omega=0.5$]
  {
	\includegraphics[width=0.96\textwidth]{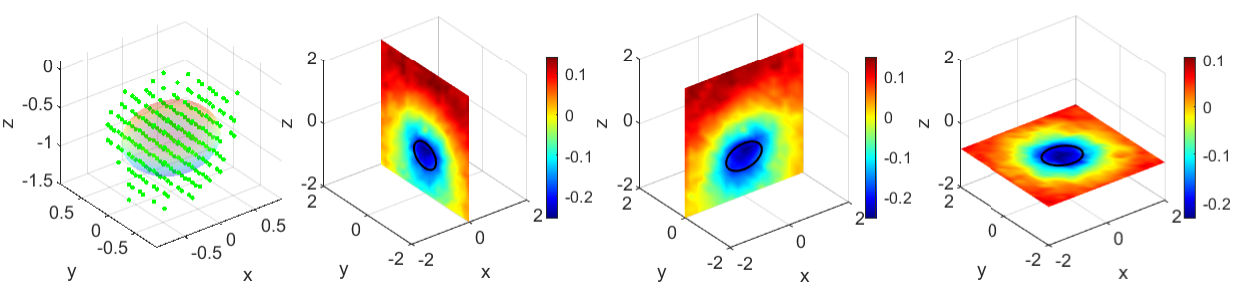}
  }
  \vspace{0.5em}

  \subfloat[$\omega=1$]
  {
	\includegraphics[width=0.96\textwidth]{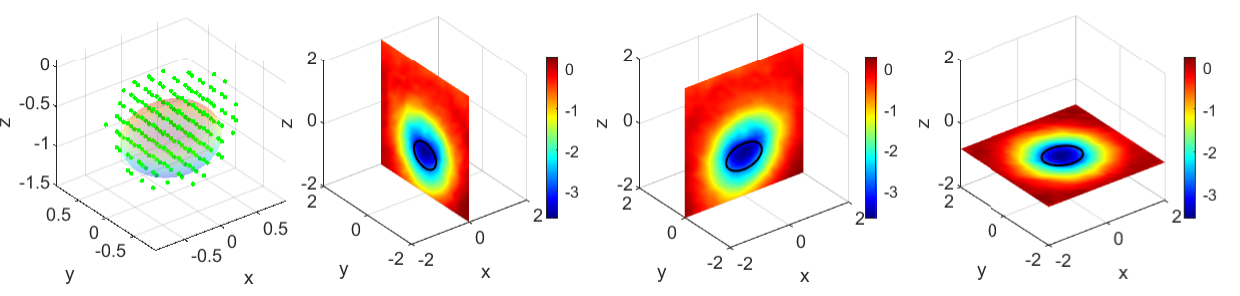}
  }
  \vspace{0.5em}
  
  \subfloat[$\omega=2$]
  {
	\includegraphics[width=0.96\textwidth]{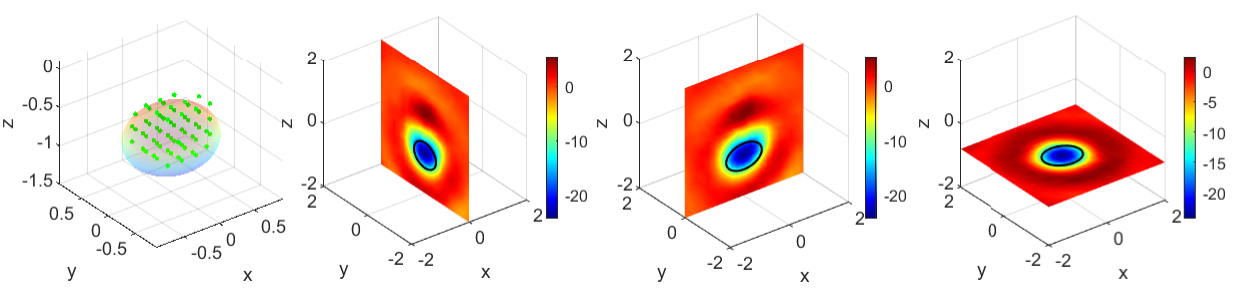}
  }
  \vspace{0.5em}
  
  \subfloat[$\omega=3$]
  {
	\includegraphics[width=0.96\textwidth]{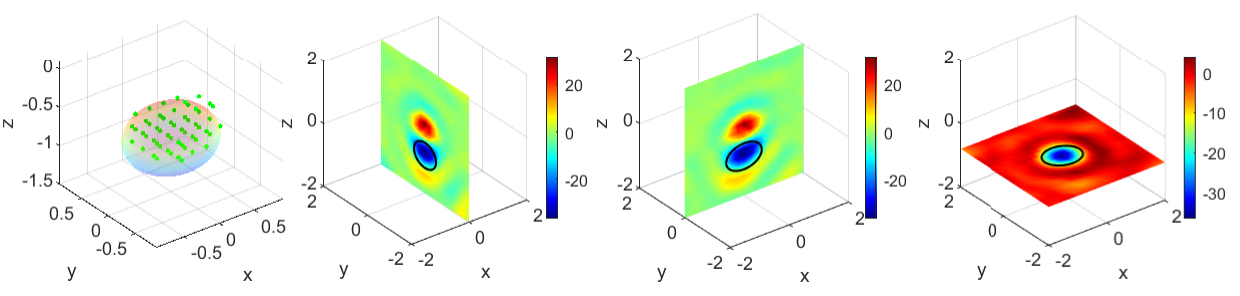}
  }
  \caption{Reconstructions of an ellipsoidal obstacle under spherical wave illuminations with different frequency $\omega$ (Example \ref{exa:topo of single obstacle for the spherical wave}). A total of $8000$ grid points are sampled uniformly in $\mathcal{D}^{\mathrm{hyp}}=(-2,\,2) \times (-2,\,2) \times (-2,\,2)$. In each subfigure, the green points in the left panel represent the reconstruction $\tilde{\Omega}$ obtained with $\tilde{C}=0.3$; the three panels on the right display the topological derivatives on the slices $\{x=0\}$, $\{y=0\}$, and $\{z=-0.8\}$, respectively, each plotted using $400$ grid points. The black solid curve indicates the obstacle boundary on the corresponding slice.}
 \label{fig:topo_der ell_sw}
\end{figure}

We choose the parameters $l=6.6,\, R_{\mathrm{source}}=8,\, N_{\mathrm{inc}}=20,\, M=30,\, R_{\mathrm{obs}}=4$, and $T=8$. For spherical-wave illuminations with angular frequencies $\omega=0.5,\,1,\,2,\,3$, Figure~\ref{fig:topo_der ell_sw} shows the reconstructions of the ellipsoid; the results are comparable to those obtained under plane wave illuminations.

In Examples~\ref{exa:topo of single obstacle for the plane wave} and~\ref{exa:topo of single obstacle for the spherical wave}, the incident directions and receiver locations are approximately uniformly distributed in space. However, these sampling patterns can substantially affect the performance of the topological derivative method. 

Next, we consider limited-aperture illuminations of the incident wave and observation through a numerical example.

\begin{example}
\label{exa:topo_der of partial data}
Consider the incident plane wave
\begin{equation*}
u^i(\boldsymbol{x},\,t) := -\sum_{\boldsymbol{d} \in I_2 }\sin \Big( \omega \big( t- \frac{\boldsymbol{x}\cdot \boldsymbol{d}+l}{c} \big) \Big) H \big(t- \frac{\boldsymbol{x}\cdot \boldsymbol{d}+l}{c} \big), \quad (\boldsymbol{x},\,t) \in \mathbb{R}^3 \times (0,\,+\infty),
\end{equation*}
where 
\begin{equation*}
    I_2 :=\{ \boldsymbol{d} \ | \boldsymbol{d}\in \mathrm{Fib}(N_{\mathrm{inc}}) \  \text{and} \ \boldsymbol{d}(3)>0 \}
\end{equation*}
denotes the subset of $\mathrm{Fib}(N_{\mathrm{inc}})$ with directions pointing toward the positive $z$-axis. The receivers on the observation surface $\Gamma_{\mathrm{obs}}$ are restricted to
\begin{equation*}
    I_1 :=\{\boldsymbol{y}= R_{\mathrm{obs}}  \boldsymbol{d} \ | \boldsymbol{d}\in \mathrm{Fib}(M) \ \text{and} \ \boldsymbol{d}(3)>0 \}, \quad R_{\mathrm{obs}} \in \mathbb{R}^+,  \quad  M \in \mathbb{N}^+,
\end{equation*}
That is, the receivers are located on the upper hemisphere of radius $R_{\mathrm{obs}}$. Using the measured data $u_\mathrm{obs}(\boldsymbol{x},\,t)$ for $\boldsymbol{x} \in I_1$ and $t\in(0,\,T)$, we reconstruct an ellipsoidal obstacle parameterized by
\begin{equation*}
\mathrm{\bf Ellipsoid:} \quad z(\theta,\phi)=\left(
\begin{array}{ccc}
0.6 & 0 & 0 \\
0 & 0.5 & 0 \\
0 & 0 & 0.4
\end{array}
\right) \mathrm{sph}(\theta,\phi) + (0,\,0,\,-0.8)^\top, \quad \theta\in[0,\,\pi], \  \phi\in[0,\,2\pi].
\end{equation*}
\end{example}

\begin{figure}[htbp] 
 \centering
 
  \subfloat[$\omega=1$]
  {
	\includegraphics[width=0.8\textwidth]{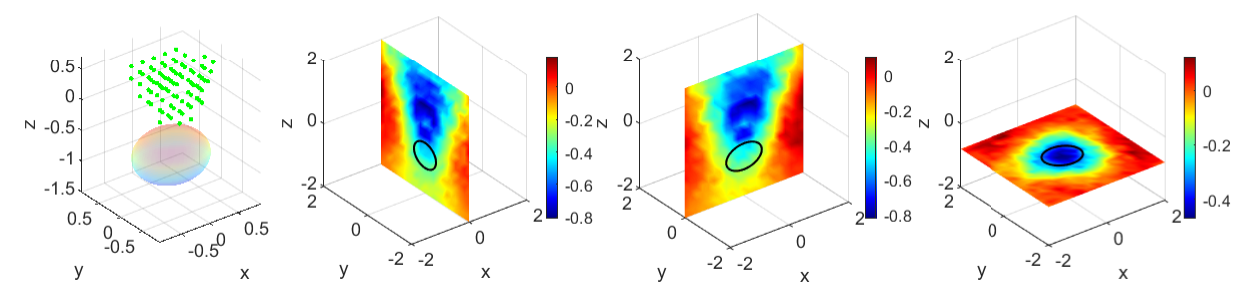}
  }
  \vspace{0.5em}

  \subfloat[$\omega=2$]
  {
	\includegraphics[width=0.8\textwidth]{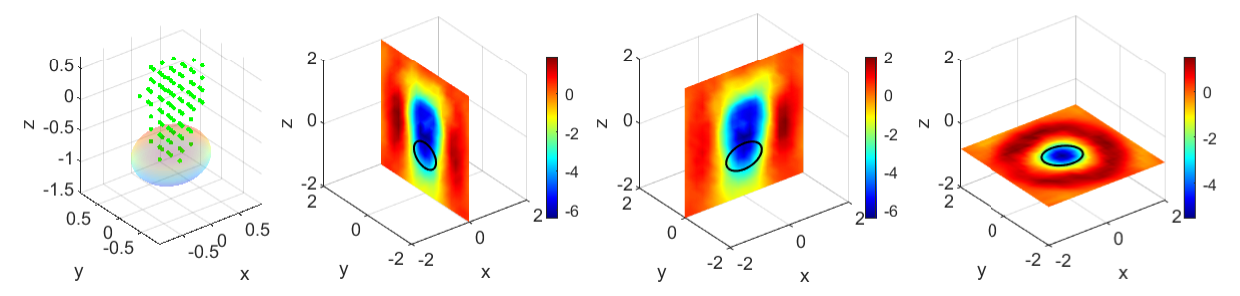}
  }
  \caption{Reconstructions of an ellipsoidal obstacle under plane wave illuminations with different frequency $\omega$ (Example~\ref{exa:topo_der of partial data}). A total of $8000$ grid points are sampled uniformly in $\mathcal{D}^{\mathrm{hyp}}=(-2,\,2) \times (-2,\,2) \times (-2,\,2)$. In each subfigure, the green points in the left panel represent the reconstruction $\tilde{\Omega}$ obtained with $\tilde{C}=0.3$; the three panels on the right display the topological derivatives on the slices $\{x=0\}$, $\{y=0\}$, and $\{z=-0.8\}$, respectively, each plotted using $400$ grid points. The black solid curve indicates the obstacle boundary on the corresponding slice.}
 \label{fig:topo_der partial data}
\end{figure}

We choose $l=1.4,\, N_{\mathrm{inc}}=40,\, M=60,\, R_{\mathrm{obs}}=4$, and $T=8$. In this setting, the cardinalities of the sets $I_1$ and $I_2$ are $30$ and $20$, respectively. For plane wave illuminations with angular frequencies $\omega=1$ and $\omega=2$, Figure \ref{fig:topo_der partial data} presents the reconstructions of the ellipsoid by the topological derivative method. Clearly, using only partial data does not allow for an accurate reconstruction of the obstacle. From the left panel, we observe that the reconstructed locations are biased above the true position, since both the incident directions and the receivers are confined to the upper half-space. Moreover, a higher angular frequency $\omega$ yields improved reconstructions; when $\omega=2$, part of the reconstructed region overlaps with the true obstacle. On the other hand, the three panels on the right indicate that the topological derivative method has markedly different predictive capability on the slices $\{x=0\}$, $\{y=0\}$ and $\{z=-0.8\}$, with the last slice being significantly more accurate than the first two. This behavior is explained by the acquisition geometry: the sets $I_1$ and $I_2$ are constructed from $\mathrm{Fib}(N_{\mathrm{inc}})$ and $\mathrm{Fib}(M)$, by retaining only directions with positive $z$-component (i.e., $\boldsymbol{d}(3)>0$), without imposing restrictions on the $x$- and $y$-components. Consequently, the dominant reconstruction bias appears primarily in the $z$-direction. Note that the above results are based on a single measurement. By varying the incident directions and receiver distributions and combining multiple measurements, the obstacle location can be reconstructed more reliably.

The above discussion focuses on the inverse scattering by a single obstacle. However, in practical applications, multiple obstacles may be present. We next assess the reconstruction performance of the topological derivative method in this setting.

\begin{example}
\label{exa:topo of mixed obstacles for the plane wave}
Consider the incident plane wave
\begin{equation*}
u^i(\boldsymbol{x},\,t) := -\sum_{\boldsymbol{d} \in \mathrm{Fib}(N_{\mathrm{inc}}) }\sin^3 \Big( \omega \big( t- \frac{\boldsymbol{x}\cdot \boldsymbol{d}+l}{c} \big) \Big) H \big(t- \frac{\boldsymbol{x}\cdot \boldsymbol{d}+l}{c} \big), \quad (\boldsymbol{x},\,t) \in \mathbb{R}^3 \times (0,\,+\infty),
\end{equation*}
where $N_{\mathrm{inc}} \in \mathbb{N}^+$. The set $I_1$ of receiver locations on the observation surface $\Gamma_{\mathrm{obs}}$ is chosen as in \eqref{eq: I_1 for all directions}. Using the measured data $u_\mathrm{obs}(\boldsymbol{x},\,t)$ for $\boldsymbol{x}\in I_1$ and $t\in(0,\,T)$, we reconstruct a composite scatterer consisting of an ellipsoidal obstacle, a cushion-shaped obstacle, and a bean-shaped obstacle. Their boundaries are parameterized by
\begin{eqnarray}
&&\mathrm{\bf Ellipsoid:} \quad z(\theta,\phi)=\gamma \left(
\begin{array}{ccc}
0.8 &0 &0 \\
0 &1 &0 \\
0 &0 &1.2
\end{array}
\right) \mathrm{sph}(\theta,\phi) + \boldsymbol{x}_{\mathrm{ell}}, \nonumber \\
&&\mathrm{\bf Cushion:} \quad z(\theta,\phi)=0.75 \gamma \sqrt{0.8+0.5(\cos 2\phi -1)(\cos 4\theta -1)}\, \mathrm{sph}(\theta,\,\phi) + \boldsymbol{x}_{\mathrm{cus}}, \nonumber \\
&&\mathrm{\bf Bean:} \quad z(\theta,\phi)=\gamma \left(
\begin{aligned}
& 0.8\sqrt{1-0.1\cos{(\pi \cos{\theta})}} \sin{\theta}\cos{\phi} \\
& 0.8\sqrt{1-0.4\cos{(\pi \cos{\theta})}} \sin{\theta}\sin{\phi}+0.3\cos{(\pi \cos{\theta})} \\
& \cos{\theta}
\end{aligned}
\right) + \boldsymbol{x}_{\mathrm{bean}}, \nonumber \\
&& \boldsymbol{x}_{\mathrm{ell}}=(0,\,0,\,-0.8)^\top, \  \boldsymbol{x}_{\mathrm{cus}}=(-0.9,\,0,\,0.8)^\top, \ \boldsymbol{x}_{\mathrm{bean}}=(0.9,\,0,\,0.9)^\top, \  \theta\in[0,\,\pi],\ \phi\in[0,\,2\pi]. \nonumber
\end{eqnarray}
\end{example}

\begin{figure}[htbp] %
 \centering
  \subfloat[reconstruction ($\omega=1$)]
  {
	\begin{minipage}{4cm}
	\centering
	\includegraphics[scale=0.3]{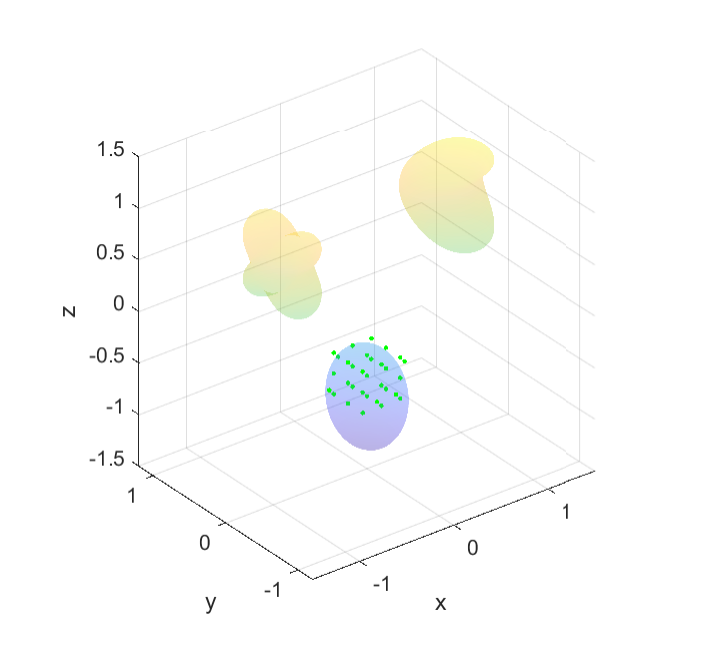}
	\end{minipage}
  }
  \subfloat[the slice $\{y=0\}$ ($\omega=1$)]
  {
	\begin{minipage}{4cm}
	\centering
	\includegraphics[scale=0.3]{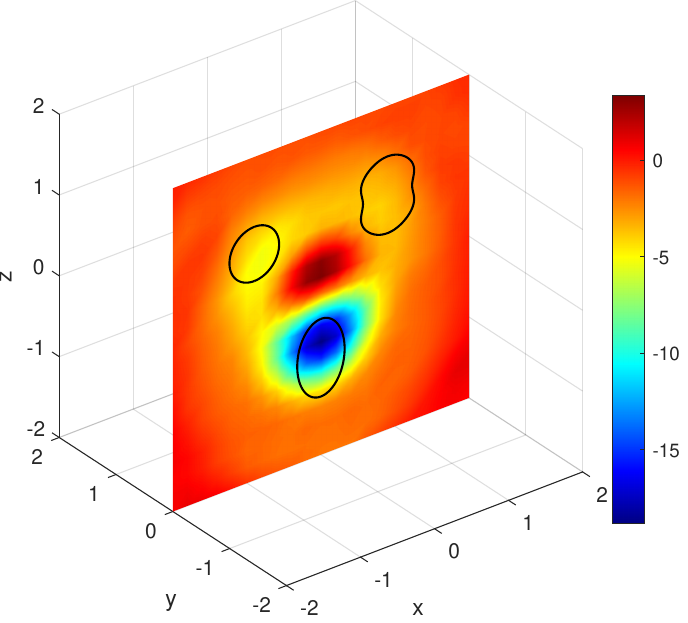}
	\end{minipage}
  }
  \subfloat[zoomed-in view ($\omega=1$)]
  {
	\begin{minipage}{4cm}
	\centering
	\includegraphics[scale=0.3]{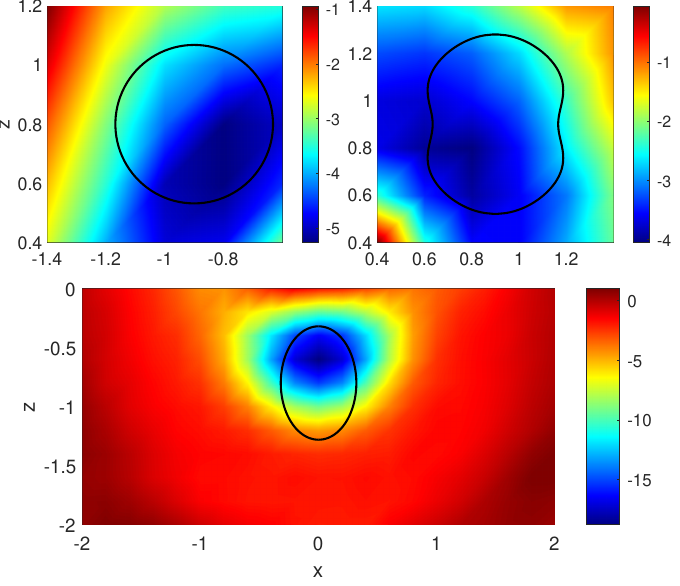}
	\end{minipage}
  }
  
  \subfloat[reconstruction ($\omega=2$)]
  {
	\begin{minipage}{4cm}
	\centering
	\includegraphics[scale=0.3]{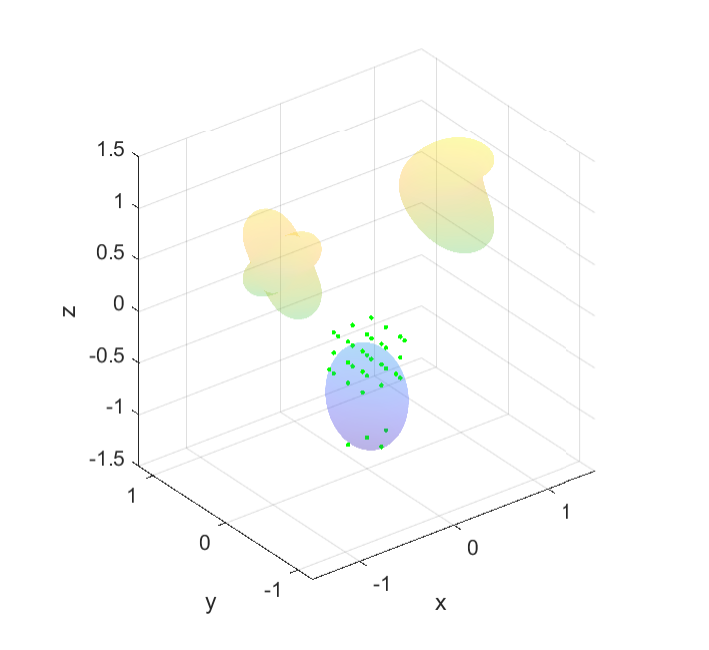}
	\end{minipage}
  }
  \subfloat[the slice $\{y=0\}$ ($\omega=2$)]
  {
	\begin{minipage}{4cm}
	\centering
	\includegraphics[scale=0.3]{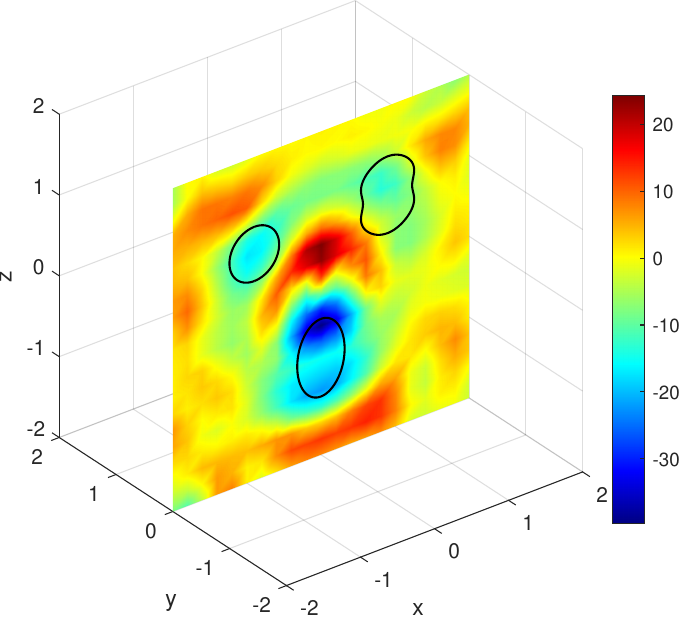}
	\end{minipage}
  }
  \subfloat[zoomed-in view ($\omega=2$)]
  {
	\begin{minipage}{4cm}
	\centering
	\includegraphics[scale=0.3]{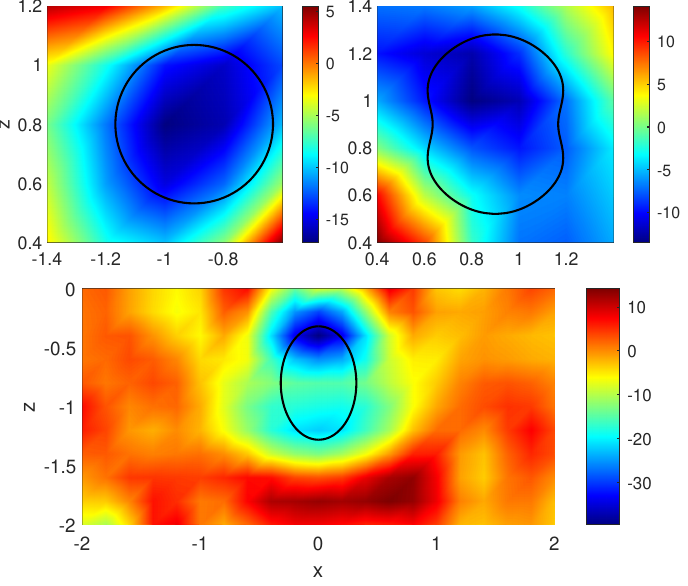}
	\end{minipage}
  }
  \caption{Reconstructions of a composite scatterer (Example~\ref{exa:topo of mixed obstacles for the plane wave}). A total of $8000$ grid points are sampled uniformly in $\mathcal{D}^{\mathrm{hyp}}=(-2,\,2) \times (-2,\,2) \times (-2,\,2)$. (a) the green points represent the reconstruction $\tilde{\Omega}$ obtained with $\tilde{C}=0.3$ and $\omega=1$; (b) topological derivatives on the slice $\{y=0\}$ plotted using 400 uniformly grid points at $\omega=1$; (c) zoomed-in view of (b) at $\omega=1$; (d) the green points represent the reconstruction $\tilde{\Omega}$ obtained with $\tilde{C}=0.3$ and $\omega=2$; (e) topological derivatives on the slice $\{y=0\}$ plotted using 400 uniformly grid points at $\omega=2$; (f) zoomed-in view of (e) at $\omega=2$.}
 \label{fig:topo_der of mixed obstacles}
\end{figure}

We choose $l=1.773,\, N_{\mathrm{inc}}=40,\, M=60,\, R_{\mathrm{obs}}=4,\, \gamma=0.4$, and $T=8$. Numerical experiments are conducted for two cases, $\omega=1$ and $\omega=2$. From Figure~\ref{fig:topo_der of mixed obstacles}, we observe that the geometry of the ellipsoidal obstacle is reconstructed comparatively clearly, whereas the cushion-shaped and bean-shaped obstacles appear blurred and are difficult to distinguish. Compared with the single obstacle case, multiple obstacle scattering introduces mutual interactions among obstacles, which substantially degrades the reconstruction quality. In this numerical experiment, a single truncation parameter $\tilde C$ is applied to all three obstacles; consequently, the obstacle producing the strongest response tends to mask the features of the other two. A comparison of the zoomed-in cross-sectional views further indicates that, when $\omega=2$, the topological derivative method can recover portions of the obstacles locally. Nevertheless, reconstructing the shape of each obstacle over the entire domain generally requires additional prior information, such as the number of obstacles.

\subsection{Reconstructions with prior information}

In this subsection, we consider the inverse problem with partial prior information about the scatterer. We first consider the single obstacle case and assume that $\Omega$ is known to be contained in the true scatterer, i.e., $\Omega \subset \Omega_0$.

\begin{example}
\label{exa:prior information inner the obstacle}
The incident wave $u^i$ and the set $I_1$ of receiver locations are given by \eqref{eq:plane wave sin_x} and \eqref{eq: I_1 for all directions}, respectively. Assume that the ball $\Omega$ centered at $(0.1,\,0.1,\,-0.8)$ with radius $r=0.4$ is known to be contained in the ellipsoid $\Omega_0$, which is parameterized by
\begin{equation*}
\mathrm{\bf Ellipsoid:} \quad z(\theta,\phi)=\left(
\begin{array}{ccc}
0.8 & 0 & 0 \\
0 & 0.7 & 0 \\
0 & 0 & 0.6
\end{array}
\right) \mathrm{sph}(\theta,\,\phi) + (0,\,0,\,-0.8)^\top, \quad \theta\in[0,\,\pi], \  \phi\in[0,\,2\pi].
\end{equation*}
Using the measured data $u_{obs}(\boldsymbol{x},\,t)$ for $\boldsymbol{x}\in I_1$ and $t\in(0,\,T)$, we reconstruct the obstacle $\Omega_0$.
\end{example}

\begin{figure}[htbp] 
 \centering
 
  \subfloat[$\omega=1$]
  {
	\includegraphics[width=0.8\textwidth]{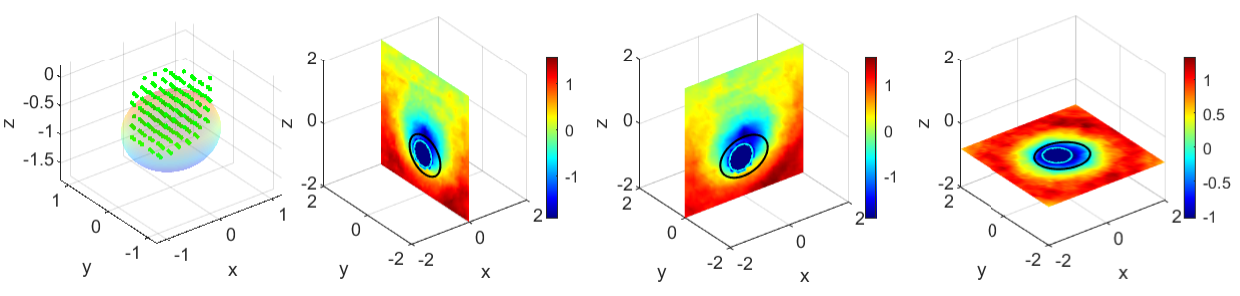}
  }
  \vspace{0.5em}

  \subfloat[$\omega=2$]
  {
	\includegraphics[width=0.8\textwidth]{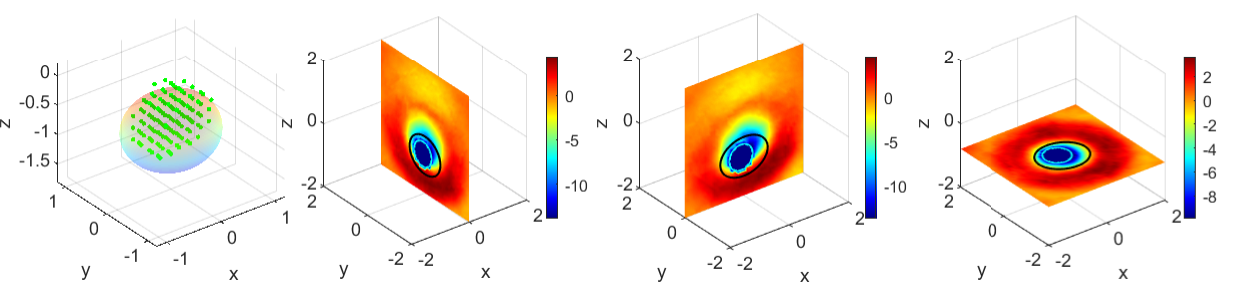}
  }
  \caption{Reconstructions under prior information (Example \ref{exa:prior information inner the obstacle}). A total of $8000$ grid points are sampled uniformly in $\mathcal{D}^{\mathrm{hyp}}=(-2,\,2) \times (-2,\,2) \times (-2,\,2)$. In each subfigure, the green points in the left panel represent the reconstruction $\tilde{\Omega}$ obtained with $\tilde{C}=0.3$; the three panels on the right display the topological derivatives on the slices $\{x=0\}$, $\{y=0\}$, and $\{z=-0.8\}$, respectively, each plotted using $400$ grid points. The black solid curve indicates the obstacle boundary on the corresponding slice.}
 \label{fig:ell_sph04_pw}
\end{figure}

We choose the parameters $l=1.6,\, N_{\mathrm{inc}}=20,\, M=30,\, R_{\mathrm{obs}}=4$, and $T=8$. Figure~\ref{fig:ell_sph04_pw} presents the reconstruction results for plane wave incidences with angular frequencies $\omega=1$ and $\omega=2$. The higher frequency yields a more accurate reconstruction, as illustrated in Figure~\ref{fig:topo_der ell_pw}. Moreover, we can obtain more reliable but smaller reconstructions by reducing the parameter $\tilde{C}$.

Then, we investigate the case in which the true scatterer consists of multiple obstacles.

\begin{example}
\label{exa:prior information outside the obstacle}
Consider the incident plane wave
\begin{equation*}
u^i(\boldsymbol{x},\,t) := - \sum_{\boldsymbol{d}\in \mathrm{Fib}(N_{\mathrm{inc}})} \sin^3 \Big( \omega \big( t- \frac{\boldsymbol{x}\cdot \boldsymbol{d}+l}{c} \big) \Big) H \big(t- \frac{\boldsymbol{x}\cdot \boldsymbol{d}+l}{c} \big), \quad (\boldsymbol{x},\,t) \in \mathbb{R}^3 \times (0,\,+\infty),
\end{equation*}
where $N_{\mathrm{inc}} \in \mathbb{N}^+$. The set $I_1$ of receiver locations on the observation surface $\Gamma_{\mathrm{obs}}$ is chosen as in \eqref{eq: I_1 for all directions}. The true scatterer $\Omega_0$ consists of an ellipsoid and a ball. The ellipsoid is parameterized by
\begin{equation*}
\mathrm{\bf Ellipsoid:} \quad z(\theta,\phi)=\left(
\begin{array}{ccc}
0.6 & 0 & 0 \\
0 & 0.5 & 0 \\
0 & 0 & 0.4
\end{array}
\right) sph(\theta,\phi) + (0.6,\,0,\,0.6)^\top, \quad \theta\in[0,\,\pi], \ \phi\in[0,\,2\pi].
\end{equation*}
Assume that the ball $\Omega$ centered at $(-1,\,0,\,-1)$ with radius $r=0.4$ is known to be contained in $\Omega_0$.
Using the measured data $u_{obs}(\boldsymbol{x},\,t)$ for $\boldsymbol{x}\in I_1$ and $t\in(0,\,T)$, we reconstruct the remaining portion of $\Omega_0$, namely, the ellipsoid.
\end{example}

\begin{figure}[htbp] 
 \centering
 
  \subfloat[$\omega=1$]
  {
	\includegraphics[width=0.4\textwidth]{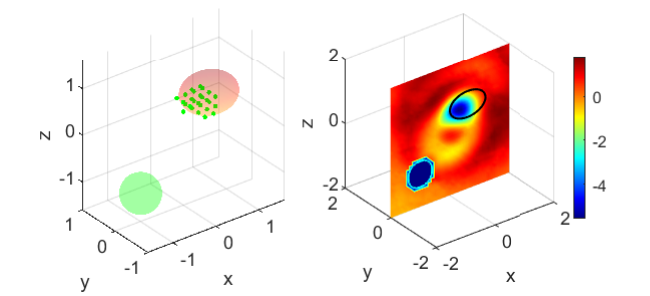}
  }
  \vspace{0.5em}

  \subfloat[$\omega=2$]
  {
	\includegraphics[width=0.4\textwidth]{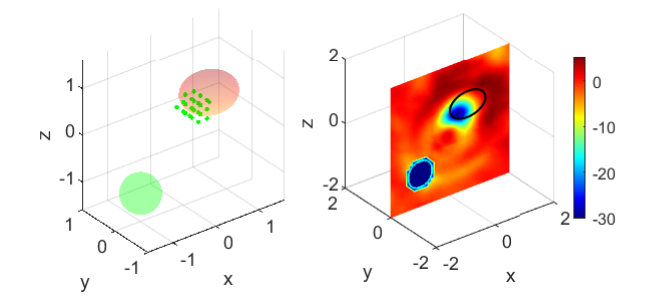}
  }
  \caption{Reconstructions under partial information (Example \ref{exa:prior information outside the obstacle}). A total of $8000$ grid points are sampled uniformly in $\mathcal{D}^{\mathrm{hyp}}=(-2,\,2) \times (-2,\,2) \times (-2,\,2)$. In each subfigure, the green points in the left panel represent the reconstruction $\tilde{\Omega}$ obtained with $\tilde{C}=0.3$; the right panel displays the topological derivatives on the slice $\{y=0\}$, plotted using $400$ grid points. The black solid curve indicates the obstacle boundary on the corresponding slice.}
 \label{fig:sph_ell_pw}
\end{figure}

We choose the parameters $l=2,\, N_{\mathrm{inc}}=30,\, M=40,\, R_{\mathrm{obs}}=4$, and $T=9$. Figure~\ref{fig:sph_ell_pw} presents the reconstruction results for plane wave incidences with angular frequencies $\omega=1$ and $\omega=2$. Using the prior information about the spherical obstacle enables the reconstruction of the ellipsoid for the multiple scattering problem. As shown in this figure, besides the ball $\Omega$, the topological derivative takes large negative values over the ellipsoid.

\section{Conclusions}
\label{sec:Conclusion}
In this paper, we investigated the problem of shape reconstruction in time-domain inverse acoustic obstacle scattering by a topological derivative method, with a particular focus on a single near-field measurement in three dimensions. We began by reformulating the reconstruction problem as a shape optimization problem and introduced a cost functional that quantifies the discrepancy between measured data and simulated wave fields. To derive the formula for the topological derivative, which serves as an indicator function for reconstructing the scatterer, we employed variational techniques and the adjoint-field approach, and analyzed the asymptotic behavior of the wave fields. A series of numerical experiments was conducted to demonstrate the effectiveness of the proposed method and its ability to capture essential geometric features, even in the presence of multiple scattering effects.

Overall, the topological derivative method provides a robust, computationally efficient, and non-iterative tool for imaging in time-domain inverse obstacle scattering problems. Future work will focus on extending the framework to more general settings. For instance, one possible direction is to allow the perturbed region to possess more general boundary characteristics, particularly under transmission boundary conditions. Such extensions could be incorporated into iterative topological derivative frameworks, thereby further enhancing the reconstruction accuracy and applicability of the proposed approach. In addition, the time-domain topological derivative method can be integrated with the level set method or extended to inverse source problems.

\bigskip
{\bf Acknowledgement:} This work was supported by the National Natural Science Foundation of China (Nos. 12471395, 12241102), the Jiangsu Provincial Scientific Research Center of Applied Mathematics under Grant No. BK20233002, and the Big Data Computing Center of Southeast University.

\end{sloppypar}
\end{document}